\documentclass[10pt]{article}
\usepackage[T1]{fontenc}
\usepackage{amsthm}
\usepackage{graphicx}%
\usepackage{float}
\usepackage{placeins}
\usepackage{needspace}
\usepackage{multirow}%
\usepackage{amsmath,amssymb,amsfonts,mathtools}%
\usepackage{mathrsfs}%
\usepackage[title]{appendix}%
\usepackage[table]{xcolor}%
\usepackage[normalem]{ulem}
\usepackage{textcomp}%
\usepackage{manyfoot}%
\usepackage{booktabs}%
\usepackage{algorithm}%
\usepackage{algorithmicx}%
\usepackage[noEnd=true,indLines=true]{algpseudocodex}%
\tikzset{algpxIndentLine/.style={draw=black,very thin}}%
\usepackage{arydshln}
\usepackage{amssymb}
\usepackage{xspace}
\usepackage{listings}%
\usepackage{arydshln}
\usepackage{enumitem}

\usepackage[numbers]{natbib}
\usepackage[a4paper]{geometry}
\usepackage[colorlinks=true,
            hypertexnames=false]{hyperref}

\usepackage{soul}

\usepackage{aliascnt}
\usepackage[capitalise,noabbrev]{cleveref}

\theoremstyle{plain}%
\newtheorem{theorem}{Theorem}[section]% meant for sectionwise 
\newaliascnt{proposition}{theorem}
\newtheorem{proposition}[proposition]{Proposition}
\aliascntresetthe{proposition}
\crefname{proposition}{Proposition}{Propositions}
\Crefname{proposition}{Proposition}{Propositions}
\newaliascnt{lemma}{theorem}
\newtheorem{lemma}[lemma]{Lemma}
\aliascntresetthe{lemma}
\crefname{lemma}{Lemma}{Lemmas}
\Crefname{lemma}{Lemma}{Lemmas}
\newaliascnt{corollary}{theorem}
\newtheorem{corollary}[corollary]{Corollary}
\aliascntresetthe{corollary}
\crefname{corollary}{Corollary}{Corollaries}
\Crefname{corollary}{Corollary}{Corollaries}

\theoremstyle{plain}%
\newtheorem{example}{Example}%
\newtheorem{remark}{Remark}%
\newtheorem{assumption}{Assumption}
\newtheorem{claim}{Claim}

\crefname{conjecture}{Conjecture}{Conjectures}
\Crefname{conjecture}{Conjecture}{Conjectures}

\numberwithin{equation}{section}

\renewcommand{\algorithmicrequire}{\textbf{Input:}}
\renewcommand{\algorithmicensure}{\textbf{Output:}}
\makeatletter
\providecommand*{\theHALG@line}{}
\renewcommand*{\theHALG@line}{\thealgorithm.\arabic{ALG@line}}
\makeatother

\def\R{{\mathbb R}}
\newcommand{\bw}{\boldsymbol{w}}
\newcommand{\bsig}{\boldsymbol{\sigma}}
\newcommand{\projsig}{\Pi_{\boldsymbol{\pi}_{\bsig}}}
\newcommand{\permsig}{{\boldsymbol{\pi}_{\bsig}}}
\newcommand{\ResidualC}{\mathcal R}
\newcommand{\ResidualCone}{\mathcal R_1}
\newcommand{\ResidualCtwo}{\mathcal R_2}
\newcommand{\ZC}{\mathcal Z_C}
\newcommand{\projC}{\Pi_C}
\newcommand{\operatorC}{\mathcal A_C}
\providecommand{\parsp}{\operatorname{par}}
\providecommand{\ri}{\operatorname{ri}}
\providecommand{\norm}[1]{\lVert #1\rVert}
\providecommand{\ip}[2]{\langle #1,#2\rangle}
\providecommand{\dist}{\operatorname{dist}}
\providecommand{\argmin}{\operatorname*{argmin}}
\providecommand{\argmax}{\operatorname*{argmax}}
\providecommand{\conv}{\operatorname{conv}}

\begin{document}

\title{Semismooth Newton Methods for Convex--Linear Minimax Optimization with Residual--Scaled Dual Face Correction}

\author{
    Yuze Ge \hspace{3em} Po Chen \hspace{3em} Rujun Jiang\thanks{Corresponding author. Email: rjjiang@fudan.edu.cn.} \\[4pt]
    {\small School of Data Science, Fudan University}
}
\date{}

\maketitle
\begin{abstract}
\unboldmath
We study semismooth Newton methods for smooth convex-linear minimax problems with polyhedral constraints,
using the natural residual to reformulate the problem as a nonsmooth equation.
Nonunique dual variables may 
cause singular or ill-conditioned Jacobians near a solution.
We introduce a correction method that moves dual variables to lower-dimensional faces and thereby constructs well-conditioned nonsingular Jacobians.
We then establish a local error bound linking the residual norm to the distance from the primal-dual solution set 
and show that dual corrections perturb the residual by at most a constant multiple of its norm.
These results guarantee finite termination of the correction, uniformly bounded Jacobian inverses, and local Q-quadratic convergence of the iterates to a single solution.
For global convergence, we exclude unbounded sequences with vanishing residuals when the primal solution set is compact and combine the Newton step with an eventually inactive proximal-point safeguard.
Numerical experiments on spectral risk minimization demonstrate the effectiveness of our method.

\end{abstract}


\section{Introduction}\label{sec:introduction}

We consider the convex-linear minimax problem where the maximization is over a compact polytope in the nonnegative orthant
\begin{equation}\label{eq:general-problem}
 \min_{x\in\R^d}\Phi(x),\qquad
 \Phi(x):=g(x)+\max_{\lambda\in C}\lambda^\top\ell(x).
\end{equation}
Here \(g:\R^d\to\R\) and
\(\ell=(\ell_1,\ldots,\ell_m):\R^d\to\R^m\).
We refer to \(x\) and \(\lambda\) as the primal and dual variables, respectively.
Models of this form arise by restricting the nonnegative Lagrange multipliers of a constrained convex program to a compact polytope~\citep{hiriarturruty1993convex, nedic2009approximate, nedic2009saddle}.
When $C$ is a permutahedron, it becomes a spectral risk minimization problem, which is widely adopted in finance and machine learning for risk aversion~\citep{cotter2006extreme, acerbi2002spectral,rockafellar2000optimization,fan2017learning,
shalevShwartz2016minimizing, daouia2019extremiles}. Other applications include 
finite-support specializations of
distributionally robust optimization with polyhedral ambiguity descriptions
\citep{WiesemannKuhnSim2014}, and several robust-learning and
multiobjective models
\citep{SagawaKohHashimotoLiang2020,MartinezBertranSapiro2020,
MohriSivekSuresh2019,LinEtAl2024Tchebycheff}. 
Common choices such as squared or logistic losses
for linear prediction and squared~$\ell_2$ regularization satisfy the
smoothness and convexity conditions below.
Throughout the paper, we make the following assumption.
\begin{assumption}\label{ass:baseline}
The set \(C\subseteq\R_+^m\) is a nonempty compact polytope, and
\(g,\ell_1,\ldots,\ell_m\) are finite-valued, convex, and twice continuously
differentiable.
\end{assumption}

A wide range of methods have been developed for solving problem~\eqref{eq:general-problem}.
First-order methods, including extragradient, optimistic gradient, and primal--dual methods,
have been widely studied~\citep{korpelevich1976extragradient, Rockafellar1976PPA, khalafi2023accelerated, Nemirovski2004Prox,MokhtariOzdaglarPattathil2020,ChambollePock2011, hamedani2021primaldual, cai2022finitetime}.
Second-order algorithms have seen limited application
 in solving constrained minimax problems~\citep{LinMertikopoulosJordan2022SecondOrder, BullinsLai2022HigherOrder, JiangMokhtari2025Optimistic, LinJordan2025Perseus}, where constrained subproblems may not be easily solvable.
Recently, a line of work has focused on semismooth Newton methods to solve the equivalent nonsmooth equation~\citep{lin2024specialized, deng2025augmented, hou2024sparse}.
The minimax problem can be written as the natural residual equation~\citep{FacchineiPang2003}
\begin{equation}\label{eq:natural-residual}
 \ResidualC(x,\lambda):=
 \bigl(\nabla g(x)+\nabla\ell(x)\lambda,\,
       \lambda-\projC(\lambda+\ell(x))\bigr)=0,
\end{equation}
where \({\nabla\ell(x):=[\nabla\ell_1(x),\ldots,\nabla\ell_m(x)]\in\R^{d\times m}}\) and \(\projC(u):=\argmin_{v\in C}\tfrac12\norm{u-v}^2\) denotes Euclidean projection.
Since $C$ is a polyhedral set, the projection operator $\projC$ is piecewise affine and strongly semismooth~\citep{han1997newton,li2020efficient}.
Together with the twice continuous differentiability of $g$ and $\ell$, this implies that the residual $\ResidualC$ is semismooth.
The semismooth Newton method (SSN) is an attractive choice for solving the nonsmooth equation $\ResidualC(x,\lambda)=0$ 
 thanks to its local superlinear convergence property~\citep{qi1993nonsmooth}. 
In general, the SSN method obtains the update direction by solving the following Newton system:
\[
  d=-\left(J+\mu I\right)^{-1} \ResidualC(x,\lambda),\qquad J\in\partial \ResidualC(x,\lambda),
\]
where $\mu\geq 0$ is a regularization parameter and \(\partial\ResidualC\) denotes the Clarke generalized Jacobian.

Applying SSN to this problem raises two issues.
First, 
local superlinear convergence of SSN often relies on strict regularity assumptions~\citep{ulbrich2011semismooth, xiao2018regularized, Qi1993Convergence, qi1993nonsmooth, FacchineiPang2003}. 
In our problem, nonunique dual variables may lead to singular or ill-conditioned Newton systems~\citep{FengDingLi2025,HuLiImWolkowicz2024}.
While regularization is often employed to stabilize the Newton system~\citep{ChenQi1994Parameterized},
 it does not by itself guarantee local superlinear convergence.
Second, away from the solution set, a Newton trial need not reduce the
residual norm \citep{FacchineiPang2003,lin2024specialized}.
A safeguard is therefore needed to ensure progress.

For the first problem, we propose a residual-scaled dual face correction on \(C\) to address the potential singularity of the Newton system.
Different dual variables may give nearly the same residual, even when one Jacobian matrix is singular and another is well conditioned.
The correction moves projected dual variables along directions to which the residual is nearly insensitive, reaching a lower-dimensional face at each step.
A residual-scaled singular-value threshold determines when to stop.
We then prove a local error bound that controls the distance to the primal--dual solution set through the residual norm.
Together with the face geometry, this bound yields finite termination, residual perturbations proportional to the current residual, and uniformly bounded inverses of the corrected Jacobians. These properties establish fast local convergence under the stated local assumptions, without regularizing the Newton system.

For the second problem, 
we combine the corrected Newton step with an inexact proximal fallback.
A residual decrease test selects between the Newton candidate and proximal fallback,
while an adaptive correction parameter removes the need for prior knowledge of local constants.
We also rule out unbounded sequences with vanishing residuals when the primal solution set is compact.
These results yield global convergence and, under the local assumptions, eventual acceptance of corrected Newton steps and Q-quadratic convergence of the iterates to a single solution.

For spectral risk polytopes, we compute the projection by sorting and isotonic regression. We use the resulting block structure to perform the dual face correction and check whether the reduced Newton system is nonsingular. Our numerical experiments evaluate the method at tight residual tolerances on spectral-risk problems, including Chebyshev approximation instances with nonunique dual solutions.
\subsection{Relation to prior work}
The notion of semismoothness was introduced by \citet{mifflin1977semismooth} and later extended to vector-valued mappings by \citet{qi1993nonsmooth}, who developed a corresponding Newton method.
The standard local superlinear convergence of SSN often relies on problem-dependent regularity assumptions, like strict complementarity and linear independence constraint qualification~\citep{Wang2023, Dontchev1998}. 
For a general variational inequality problem, BD-regularity and partial smoothness are often employed~\citep{qi1993nonsmooth, LewisWylie2021,Lee2023Manifold, Qi1993Convergence, FacchineiPang2003}.
For Problem~\eqref{eq:general-problem}, multiple values of the maximization variable $\lambda$ may satisfy the saddle-point conditions at the same primal solution.
This nonuniqueness can lead to singular Jacobian matrices, so standard nonsingularity assumptions need not hold.
An alternative approach is to select a nonsingular element of the generalized Jacobian
at the current point or at a nearby point~\citep{FengDingLi2025, HuLiImWolkowicz2024, DingFengLi2026PolyhedralProjection}.

The most closely related recent work is
\citet{DingFengLi2026PolyhedralProjection}. 
They study the projection onto a polyhedral set and use different dual variables that produce the same projection
 to obtain a nonsingular Jacobian matrix.
Our work, however, focuses on the generally non-monotone natural residual of a minimax problem where the dual variable is  constrained to lie in a polyhedral set.
The dual variable is coupled with the primal variable both through the residual and within the projection.
Changing the dual variable can also change the residual. We therefore bound this
change relative to the current residual, as explained in
Subsection~\ref{subsec:face-reduce}.

For global progress, we use the proximal point method~\citep{Rockafellar1976PPA}; its behavior under metric subregularity is studied by \citet{leventhal2009metric}.
In our algorithm the proximal steps are a safeguard: the natural residual decides whether to keep a projected Newton candidate, and an inexact proximal sequence reduces the residual by the required factor when the Newton candidate is rejected.

For the spectral polytope, projection reduces, after sorting, to
an isotonic problem \citep[Section~3]{lim2016efficient}; 
 the latter is solved by the classical pool-adjacent-violators algorithm~\citep{barlow1972statistical,best1990active}.
In their semismooth Newton augmented Lagrangian method for sparse spectral risk optimization,
\citet{XiaoJiangLiSun2026Spectral} use the block structure of the isotonic projection to help form positive definite Newton systems for the augmented Lagrangian subproblems.
Our specialization also uses this structure to identify the current face, construct its tangent basis, evaluate the effect of its directions on stationarity, and compute a maximal move to a smaller face without enumerating subsets.

\paragraph{Notation.}
Unsubscripted norms are Euclidean for vectors and induced Euclidean for
matrices; \(\norm{\cdot}_{\rm F}\) denotes the Frobenius norm. For \(q\in C\),
\(N_C(q):=\{v:\ip{v}{w-q}\le0\text{ for every }w\in C\}\) is the normal cone. For a vector \(y\) and a nonempty closed set \(S\) in the
same Euclidean space, set
\(\dist(y,S):=\inf_{v\in S}\norm{y-v}\).
For a nonempty face \(\mathcal F\) of \(C\), write
\(\parsp\mathcal F:=\operatorname{span}(\mathcal F-\mathcal F)\), and use
\(\ri\mathcal F\), \(\operatorname{rbd}\mathcal F\), and
\(\operatorname{ext}\mathcal F\) for its relative interior, relative boundary,
and extreme points. For \(q\in C\), \(\mathcal F_{\min}(q)\) is the smallest
face containing \(q\). The symbols \(I\) and \(\mathbf1\) denote an identity
matrix and an all-ones vector of the required dimensions.
For brevity, we write \(z=(x,\lambda)\) and
\(\ResidualC(z)=(\ResidualCone(z),\ResidualCtwo(z))\).
We denote the residual norm by \(r(z):=\norm{\ResidualC(z)}\)
and its zero set by \(\ZC:=\ResidualC^{-1}(0)\).
We write \(\Omega_C:=\R^d\times C\) for the feasible set.
Coordinates that are identically zero on \(C\) can be deleted together with their unused losses. We therefore assume that no coordinate of \(C\) is identically zero.

\paragraph{Organization.}
Section~\ref{sec:general-model} introduces the residual and the selected Jacobian matrix. Section~\ref{sec:residual-reliability} establishes local error bounds
and  boundedness of small residual sublevel sets.
Section~\ref{sec:residual-face-geometry} develops the dual face
correction and establishes finite termination, residual perturbation bounds,
and uniform invertibility of the corrected Jacobian matrices.
It then defines a corrected Newton trial and proves its quadratic accuracy.
Section~\ref{sec:global-algorithm} presents an adaptive face-corrected
semismooth Newton method with a proximal fallback and proves global residual
convergence and eventual Q-quadratic convergence of the iterates. Sections~\ref{sec:spectral-realization}
and~\ref{sec:numerical-experiments} give the spectral-risk specialization and
the numerical experiments. Longer proofs are collected in the appendices.

\section{Residual Formulation and Jacobian Matrices}
\label{sec:general-model}
We relate zeros of \(\ResidualC\) to minimax solutions and construct the associated Jacobian matrices.

\begin{proposition}
\label{prop:general-residual-kkt}
Under Assumption~\ref{ass:baseline}, \(x^*\) minimizes \eqref{eq:general-problem}
if and only if there exists \(\lambda^*\in C\) with
\(\ResidualC(x^*,\lambda^*)=0\). For every such pair \((x^*,\lambda^*)\), \(\lambda^*\in\arg\max_{q\in C}q^\top\ell(x^*)\) and \(\nabla g(x^*)+\nabla\ell(x^*)\lambda^*=0\).
\end{proposition}
\begin{proof}
Projection optimality gives
\(\ResidualCtwo(x^*,\lambda^*)=0\) if and only if
\(\lambda^*\in\argmax_{q\in C}q^\top\ell(x^*)\).
Since the maximizer set is convex and the gradient is affine in the dual
variable, Danskin's theorem
\citep[Appendix~B.5, Proposition~B.22(b)]{bertsekas2016nonlinear}
gives the convex subdifferential
\[
 \partial\Phi(x^*)=
 \{\nabla g(x^*)+\nabla\ell(x^*)\lambda:
 \lambda\in\argmax_{q\in C}q^\top\ell(x^*)\}.
\]
Thus \(0\in\partial\Phi(x^*)\) is equivalent to
\(\ResidualC(x^*,\lambda^*)=0\) for some \(\lambda^*\in C\).
Convexity of \(\Phi\) proves the claim.
\qedhere
\end{proof}

For a primal solution \(x^*\), define  the set of associated dual solutions by
\begin{equation}\label{eq:optimal-dual-set}
 \Lambda(x^*):=\{\lambda\in\argmax_{q\in C}q^\top\ell(x^*):\
 \nabla g(x^*)+\nabla\ell(x^*)\lambda=0\},
\end{equation}
which need not be a singleton.
By Proposition~\ref{prop:general-residual-kkt},
\(\{x^*\}\times\Lambda(x^*)=
\ZC\cap(\{x^*\}\times C)\).

We will use the projector onto the space parallel to the
smallest face containing the projected point. The Han--Sun construction
below shows that this projector can be used to form a Jacobian matrix for the residual
\citep{han1997newton}.
Write \(C=\{q:Gq\le h,\ Eq=s\}\), where the equality constraints, if any, are linearly independent.
For \(u\in\R^m\), let \(p=\projC(u)\) be the projection and \(I(u):=\{i:(Gp)_i=h_i\}\) be the active index set at \(p\). 
The projection problem has polyhedral constraints, so its KKT multiplier set is nonempty:
\[
  \mathcal M_C(u):=\{(\alpha,\beta):
 p-u+G^\top\alpha+E^\top\beta=0,\
 \alpha\ge0,\ \alpha_{I(u)^c}=0\}.
\]
For \(K\subseteq I(u)\), let \(G_K\) contain the rows of \(G\)
indexed by \(K\), and set \(R_K:=[G_K^\top\ E^\top]^\top\).
Define the index set
\[
\begin{aligned}
 \mathcal D_C(u)=\{K\subseteq I(u):{}&
 \exists(\alpha,\beta)\in\mathcal M_C(u),\
 \operatorname{supp}(\alpha)\subseteq K,\ R_K\text{ has full row rank}\},
\end{aligned}
\]
which is nonempty~\citep{han1997newton}.
The Han--Sun family of projection matrices is
\citep{han1997newton}
\begin{equation}\label{eq:hs-jacobian}
 \mathcal P_C^{\rm HS}(u):=
 \{I-R_K^\top(R_KR_K^\top)^{-1}R_K:K\in\mathcal D_C(u)\}.
\end{equation}

We use the Han--Sun family to construct Jacobian matrices for \(\ResidualC\).
Let \(H(x,\lambda):=\nabla^2g(x)+\sum_{i=1}^m\lambda_i\nabla^2\ell_i(x)\).
For any orthogonal projector \(P\), define 
\begin{equation}\label{eq:general-newton-matrix}
 J(z;P):=
 \begin{bmatrix}
 H(x,\lambda)&\nabla\ell(x)\\
 -P{\nabla\ell(x)}^\top&I-P
 \end{bmatrix},
\end{equation}
\begin{equation}\label{eq:general-newton-derivative}
 \mathcal J_C(z):=\{J(z;P):P\in\mathcal P_C^{\rm HS}(\lambda+\ell(x))\}.
\end{equation}
The next proposition gives the approximation property needed in the convergence analysis.

\begin{proposition}
\label{prop:all-active-newton-derivative}
For every
reference input \( u\), there is a neighborhood
\(\mathcal U( u)\) on which
\begin{equation}\label{eq:all-active-moving-selector}
 \projC(\widehat u)-\projC(u)-\widehat P_C(\widehat u-u)=0
 \qquad \forall \widehat u\in\mathcal U(u),\, \forall \widehat P_C\in\mathcal P_C^{\rm HS}(\widehat u).
\end{equation}
Moreover, for every \(z\), there is a neighborhood \(\mathcal U(z)\) on which
\begin{equation}\label{eq:residual-newton-derivative}
 \ResidualC(\widehat z)-\ResidualC(z)
 -\widehat J(\widehat z- z)
 =o(\norm{\widehat z-z})
 \qquad \forall \widehat z\in\mathcal U(z),\, \forall \widehat J\in\mathcal J_C(\widehat z).
\end{equation}
\end{proposition}

The projection identity gives the second-block expansion,
while Taylor's formula handles the smooth terms. The details are given in
Appendix~\ref{app:hs-reductions}.

Finally, we use the minimal-face projector to select a Jacobian matrix from this family.
For \(u\in\R^m\), let \(p=\projC(u)\) and define the minimal-face projector by
\begin{equation}\label{eq:all-active-projector}
 P_C(u):=\Pi_{\parsp\mathcal F_{\min}(p)}.
\end{equation}
Appendix~\ref{app:hs-reductions} proves the following lemma and explains why redundant active rows and equality elimination leave the projector unchanged.

\begin{lemma}
\label{lem:rrc-all-active-hs}
For every \(u\in\R^m\), the minimal-face projector \(P_C(u)\)
defined in \eqref{eq:all-active-projector} satisfies
\[
 P_C(u)\in\mathcal P_C^{\rm HS}(u).
\]
\end{lemma}
We use the minimal-face projector \(P_C\) throughout the paper.

We now describe the semismooth Newton step underlying the methods developed
in this paper. Given an iterate \(z_k=(x_k,\lambda_k)\), define
\(J_k:=J(z_k;P_C(\lambda_k+\ell(x_k)))\).
The corresponding Newton equation and trial point take the form
\[
 J_kd_k=-\ResidualC(z_k),
 \qquad z_k^{\rm N}=z_k+d_k.
\]
The matrix \(J_k\) may be singular. The face correction developed below addresses this problem.

\section[Error Bounds and Boundedness of Residual Sublevel Sets]{Error Bounds and Boundedness of  Residual Sublevel Sets}
\label{sec:residual-reliability}
We establish local error bounds  for the
primal--dual residual. We also show that, for all sufficiently small \(t>0\),
the residual sublevel set \(\{(x,\lambda)\in\R^d\times\R^m_+:\norm{\ResidualC(x,\lambda)}\le t\}\) is bounded.
The error bounds support the dual face correction and local convergence
analysis in Section~\ref{sec:hs-correction}, while the boundedness result
is used in the global convergence analysis in
Section~\ref{sec:global-algorithm}.

\subsection{Local error bounds}
\label{sec:local-error-bounds}

Recall that the zero set of the primal--dual residual is \(\ZC=\{z:\ResidualC(z)=0\}\).
For \(\varepsilon>0\), let
\(\ZC^\varepsilon:=\{z:\dist(z,\ZC)\le\varepsilon\}\)
denote the closed \(\varepsilon\)-neighborhood of \(\ZC\).
For a primal solution \(x^*\), write \(\Lambda^*:=\Lambda(x^*)\)
for the associated optimal dual solution set defined in~\eqref{eq:optimal-dual-set}.

To obtain an error bound near the entire solution set, we impose a curvature condition at \(x^*\) that holds uniformly over \(\Lambda(x^*)\).
\begin{assumption}\label{ass:uniform-solution-curvature}
Let \(z^*=(x^*,\lambda^*)\) be a zero of the primal--dual residual \(\ResidualC\).
There exists \(m_*>0\) such that
\[
 H(x^*,\lambda)\succeq m_*I \qquad \text{for every } \lambda\in
 \Lambda(x^*).
\]
\end{assumption}
Under Assumption~\ref{ass:baseline}, a sufficient condition for
Assumption~\ref{ass:uniform-solution-curvature} is that \(g\) be strongly convex.
In this case, for some \(\gamma>0\),
\(H(x,\lambda)\succeq\nabla^2g(x)\succeq\gamma I\) for all
\(x\in\R^d\) and \(\lambda\in C\).

The following theorem gives a local error bound near \(z^*\) and, under Assumption~\ref{ass:uniform-solution-curvature}, a uniform error bound in a neighborhood of \(\ZC\).

\begin{theorem}[Primal--dual error bounds]
\label{thm:ambient-error-bounds}
Suppose Assumption~\ref{ass:baseline} holds, and fix
\(z^*=(x^*,\lambda^*)\in\ZC\).

\emph{(a) Pointwise bound.} If \(H(x^*,\lambda^*)\succ0\), then \(x^*\) is
the unique primal minimizer, \(\ZC=\{x^*\}\times\Lambda^*\), and there are
\(\varepsilon,\kappa_*>0\) such that
\[
 \dist(z,\ZC)\le\kappa_*\norm{\ResidualC(z)}
 \qquad(\norm{z-z^*}\le\varepsilon).
\]

\emph{(b) Uniform bound.} If
Assumption~\ref{ass:uniform-solution-curvature} holds, then \(x^*\) is the
unique primal minimizer, \(\ZC=\{x^*\}\times\Lambda^*\) is compact, and there
are \(\varepsilon,\kappa_{\rm EB}>0\) such that
\begin{equation}\label{eq:uniform-ambient-eb}
 \dist(z,\ZC)\le\kappa_{\rm EB}\norm{\ResidualC(z)}
 \qquad(z\in{\ZC^\varepsilon}).
\end{equation}
\end{theorem}

Both bounds hold without requiring \(\lambda\in C\).

The pointwise bound uses curvature at one optimal dual variable;
the uniform bound uses curvature throughout \(\Lambda^*\).
The following example shows that curvature at one optimal dual variable does not in general yield an error bound uniform over the entire dual solution set.

\begin{example}
    Let
    \(C=\Delta_2:=\{\lambda\in\R_+^2:\lambda_1+\lambda_2=1\}\), \(g=0\), \(\ell_1(x)=x^2/2\), and
    \(\ell_2(x)=0\). 
    Then
    \(\Lambda^*=C\), \(\ZC=\{0\}\times\Delta_2\), 
    and
    \(H(0,\lambda)=\lambda_1\). 
    At the optimal multiplier \(\lambda^*=(1,0)\), we have
    \(H(0,\lambda^*)=1>0\), so the curvature condition in Theorem~\ref{thm:ambient-error-bounds}(a) holds.
    For \(z_x=(x,(0,1))\) and small \(x\),
    \begin{gather*}
     \projC\bigl((0,1)+\ell(x)\bigr)
     ={\left(\frac{x^2}{4},1-\frac{x^2}{4}\right)},\qquad
     \norm{\ResidualC(z_x)}=\frac{x^2}{2\sqrt2},\qquad
     \dist(z_x,\ZC)=|x|.
    \end{gather*}
    Since \(\dist(z_x,\ZC)/\norm{\ResidualC(z_x)}
    =2\sqrt{2}/|x|\to\infty\) as \(x\to0\), the local error bound fails at
    \((0,(0,1))\). Hence no uniform error bound holds on any neighborhood of \(\ZC\).
    \hfill\qedsymbol
\end{example}

We prove the theorem using the following local estimates.
\begin{lemma}[Local dual estimates]\label{lem:local-dual-growth}
Suppose Assumption~\ref{ass:baseline} holds, \(z^*=(x^*,\lambda^*)\in\ZC\),
and \(H(x^*,\lambda^*)\succ0\). There are bounded convex neighborhoods
\(X\) of \(x^*\) and \(U\) of \(\lambda^*\), a Lipschitz \(C^1\) map
\(m:U\to X\), and constants \(\gamma,c>0\) such that
\(\ResidualCone(m(\lambda),\lambda)=0\),
\(m(\nu)=x^*\) for \(\nu\in\Lambda^*\cap U\), and
\begin{equation}\label{eq:critical-map-estimate}
 \norm{x-m(\lambda)}\le\gamma^{-1}\norm{\ResidualCone(x,\lambda)}
 \qquad ((x,\lambda)\in X\times U).
\end{equation}
Moreover, for every
\(\lambda\in\R^m\) sufficiently close to \(\lambda^*\),
\begin{equation}\label{eq:projected-multiplier-eb}
 \dist(\lambda,\Lambda^*)
 \le c\norm{\lambda-\projC(\lambda+\ell(m(\lambda)))}.
\end{equation}
\end{lemma}

\begin{proof}[Proof of Lemma~\ref{lem:local-dual-growth}]
\textit{Step 1. Primal estimate.}\quad
Set \(f_\lambda(x):=g(x)+\lambda^\top\ell(x)\).
The implicit-function theorem and \(H(x^*,\lambda^*)\succ0\) give a
\(C^1\) map \(m\) with \(m(\lambda^*)=x^*\) and
\(\ResidualCone(m(\lambda),\lambda)=0\).
Choose bounded open convex neighborhoods \(X,U\) so that \(m\) is defined
near \(\overline U\), \(m(\overline U)\subset X\), and, for some
\(0<\gamma\le M\),
\begin{equation}\label{eq:local-H-bounds}
 \gamma I\preceq H(x,\lambda)\preceq MI
 \qquad ((x,\lambda)\in\overline X\times\overline U).
\end{equation}
For every \(\lambda\in U\), \(m(\lambda)\) is therefore the unique
minimizer of \(f_\lambda\) on the same neighborhood \(X\).
Integrating the lower Hessian bound along \([m(\lambda),x]\) gives
\[
 \gamma\norm{x-m(\lambda)}^2
 \le\ip{\ResidualCone(x,\lambda)}{x-m(\lambda)},
\]
which proves \eqref{eq:critical-map-estimate} by Cauchy--Schwarz.
For \(\nu\in\Lambda^*\cap U\), \(x^*\) is stationary, so uniqueness gives
\(m(\nu)=x^*\). Continuity of \(Dm\) near compact \(\overline U\) makes
\(m\) Lipschitz on \(U\).

\smallskip\noindent\textit{Step 2. Dual growth.}\quad
Define
\[
 \widetilde f(\lambda):=-\min_{x\in X}f_\lambda(x)
 =-g(m(\lambda))-\lambda^\top\ell(m(\lambda)),
 \qquad \lambda\in U.
\]
For each fixed \(x\in X\), \(f_\lambda(x)\) is affine in \(\lambda\),
so \(\widetilde f\) is convex on \(U\).
Stationarity gives
\(\nabla\widetilde f(\lambda)=-\ell(m(\lambda))\).
The Lipschitz continuity of \(m\) on \(U\) and of \(\ell\) on \(X\)
also makes this gradient Lipschitz.
Define
\(\psi(\lambda):=\max_{q\in C}q^\top\ell(x^*)-\lambda^\top\ell(x^*)\).
For \(\lambda\in C\cap U\), the Hessian bounds in
\eqref{eq:local-H-bounds} give the following estimate with
\(c_0=\gamma/(2M^2)\):
\[
 \begin{aligned}
 \widetilde f(\lambda)+\Phi(x^*)
 &=\psi(\lambda)+f_\lambda(x^*)-f_\lambda(m(\lambda))\\
 &\ge\psi(\lambda)+c_0\norm{\ResidualCone(x^*,\lambda)}^2.
 \end{aligned}
\]
By \eqref{eq:optimal-dual-set},
\(\Lambda^*=\{\lambda\in C:\psi(\lambda)=0,\
\ResidualCone(x^*,\lambda)=0\}\).
These are affine conditions in \(\lambda\), so Hoffman's bound
\citep[Section~2]{hoffman1952approximate} gives \(\kappa_H>0\) with
\[
 \dist(\lambda,\Lambda^*)
 \le\kappa_H\bigl(\psi(\lambda)+\norm{\ResidualCone(x^*,\lambda)}\bigr)
 \qquad(\lambda\in C).
\]
Shrink \(U\) so that \(0\le\psi\le1\) on \(C\cap U\).
Squaring this bound and using \(\psi^2\le\psi\) gives, for some
\(\alpha>0\),
\begin{equation}\label{eq:multiplier-quadratic-growth}
 \widetilde f(\lambda)+\Phi(x^*)\ge\alpha\dist(\lambda,\Lambda^*)^2
 \qquad(\lambda\in C\cap U).
\end{equation}
On \(\Lambda^*\cap U\), \(m(\lambda)=x^*\) and \(\psi(\lambda)=0\),
so \(\widetilde f(\lambda)=-\Phi(x^*)\).

\smallskip\noindent\textit{Step 3. Projection estimate.}\quad
Set \(\lambda^+:=\projC(\lambda+\ell(m(\lambda)))\), and choose a nearest
\(\nu^+\in\Lambda^*\) to \(\lambda^+\).
As \(\lambda\to\lambda^*\), both \(\lambda^+\) and \(\nu^+\) tend to
\(\lambda^*\). Thus \(\lambda,\lambda^+,\nu^+\) lie in \(U\) when
\(\lambda\) is sufficiently close to \(\lambda^*\), even when \(\lambda\notin C\).
Projection optimality gives
\(\lambda-\lambda^+-\nabla\widetilde f(\lambda)\in N_C(\lambda^+)\).
Let \(L_f\) be a Lipschitz constant of \(\nabla\widetilde f\) on \(U\).
Convexity, this normal-cone relation, and
\eqref{eq:multiplier-quadratic-growth} give
\[
 \begin{aligned}
 \alpha\dist(\lambda^+,\Lambda^*)^2
 &\le\widetilde f(\lambda^+)-\widetilde f(\nu^+)\\
 &{\le\ip{\nabla\widetilde f(\lambda^+)}{\lambda^+-\nu^+}}\\
 &{\le(1+L_f)\norm{\lambda-\lambda^+}\norm{\lambda^+-\nu^+}.}
 \end{aligned}
\]
Hence
\(\dist(\lambda^+,\Lambda^*)\le(1+L_f)\alpha^{-1}\norm{\lambda-\lambda^+}\).
The triangle inequality proves \eqref{eq:projected-multiplier-eb}.
\qedhere
\end{proof}

\begin{proof}[Proof of Theorem~\ref{thm:ambient-error-bounds}]
\emph{(a)} The convex function
\(f_{\lambda^*}(x):=g(x)+(\lambda^*)^\top\ell(x)\) is stationary at
\(x^*\) with positive definite Hessian. Thus \(x^*\) is a strict local
minimizer and, by convexity, the unique global minimizer of \(f_{\lambda^*}\).
The projection residual gives \(\ell(x^*)\in N_C(\lambda^*)\), so
\(\Phi(x^*)=f_{\lambda^*}(x^*)\). For every \(x\ne x^*\),
\[
 \Phi(x)\ge f_{\lambda^*}(x)>f_{\lambda^*}(x^*)=\Phi(x^*).
\]
Hence \(x^*\) is also the unique primal minimizer.
Proposition~\ref{prop:general-residual-kkt} gives
\(\ZC=\{x^*\}\times\Lambda^*\).

Take \(m,X,U,\gamma,c\) from Lemma~\ref{lem:local-dual-growth}, and let
\(L_\ell,L_m\) be Lipschitz constants of \(\ell\) on \(X\) and \(m\) on \(U\).
Comparing projections at \(m(\lambda)\) and \(x\), nonexpansiveness and
\eqref{eq:critical-map-estimate} give
\[
 \begin{aligned}
 \norm{\lambda-\projC(\lambda+\ell(m(\lambda)))}
 &\le\norm{\ResidualCtwo(x,\lambda)}+\norm{\ell(x)-\ell(m(\lambda))}\\
 &\le\norm{\ResidualCtwo(x,\lambda)}
       +L_\ell\gamma^{-1}\norm{\ResidualCone(x,\lambda)}.
 \end{aligned}
\]
Consequently,
\[
 \dist(\lambda,\Lambda^*)
 \le c\bigl(\norm{\ResidualCtwo(x,\lambda)}
       +L_\ell\gamma^{-1}\norm{\ResidualCone(x,\lambda)}\bigr).
\]
Choose a nearest point \(\nu\in\Lambda^*\) to \(\lambda\).
Since \(\lambda^*\in\Lambda^*\), the bound
\(\norm{\nu-\lambda^*}\le\norm{\nu-\lambda}
+\norm{\lambda-\lambda^*}\le2\norm{\lambda-\lambda^*}\)
ensures \(\nu\in U\) after shrinking the neighborhood.
Using \(m(\nu)=x^*\), we obtain
\[
 \norm{x-x^*}
 \le\norm{x-m(\lambda)}+\norm{m(\lambda)-m(\nu)}
 \le\gamma^{-1}\norm{\ResidualCone(x,\lambda)}
       +L_m\dist(\lambda,\Lambda^*).
\]
Combining these estimates with
\(\dist(z,\ZC)\le\norm{x-x^*}+\dist(\lambda,\Lambda^*)\)
proves part~\emph{(a)} in a sufficiently small neighborhood of \(z^*\).

\emph{(b)} Since \(\Lambda^*\) is closed in compact \(C\),
\(\ZC=\{x^*\}\times\Lambda^*\) is compact.
The curvature assumption lets part~\emph{(a)} apply at every point of
\(\ZC\). Finitely many of the resulting open neighborhoods cover
\(\ZC\), and their union contains \(\ZC^\varepsilon\) for some
\(\varepsilon>0\). Taking the largest local error-bound constant proves
\eqref{eq:uniform-ambient-eb}.
\qedhere
\end{proof}

\subsection[Boundedness of Small Residual Sublevel Sets]{ Boundedness of Small Residual Sublevel Sets}
\label{sec:small-residual-boundedness}

In smooth convex minimization, a nonempty compact solution set prevents
the gradient from tending to zero along an unbounded sequence
\citep[Corollary~12.38]{rockafellarwets1998}.
Theorem~\ref{thm:small-residual-boundedness} gives the analogous property
for the natural primal--dual residual. Vanishing of its second block
keeps the dual variables bounded. We then combine the first block with
projection optimality to contradict the growth of \(\Phi\).

\begin{theorem}[{ Boundedness of Small Residual Sublevel Sets}]
\label{thm:small-residual-boundedness}
Let \(C\subseteq\R_+^m\) be nonempty, compact, and convex, and suppose
\(g,\ell_1,\ldots,\ell_m\) are finite-valued, convex, and continuously
differentiable. Assume that no coordinate of \(C\) is identically zero, that
is, for every \(i\) there exists \(q\in C\) with \(q_i>0\), and that the primal solution set 
\(\argmin\Phi\) defined in \eqref{eq:general-problem} is nonempty and compact. Then there are
\(\varepsilon>0\) and \(M<\infty\) such that
\[
 \lambda\ge0,\quad
 \norm{\ResidualC(x,\lambda)}\le\varepsilon
 \quad\Longrightarrow\quad
 \norm{(x,\lambda)}\le M.
\]
\end{theorem}
\begin{proof}
If the conclusion failed, we could choose
\(z^k=(x^k,\lambda^k)\), with \(\lambda^k\ge0\),
\(\norm{z^k}\ge k\), and \(\norm{\ResidualC(z^k)}\le k^{-1}\).

\smallskip\noindent\textit{Step 1. Bounded dual variables.}\quad
Set \(p^k:=\projC(\lambda^k+\ell(x^k))\) and
\(e^k:=\lambda^k-p^k=\ResidualCtwo(z^k)\).
Then \(e^k\to0\). Since \(p^k\in C\) and \(C\) is compact,
\(\lambda^k=p^k+e^k\) is bounded, so \(\rho_k:=\norm{x^k}\to\infty\).
Passing to a subsequence, we may assume
\(\lambda^k\to\lambda^\infty\in C\) and \(p^k\to\lambda^\infty\).

\smallskip\noindent\textit{Step 2. Stationarity estimate.}\quad
Since \(\lambda^k\ge0\), the function \(g+(\lambda^k)^\top\ell\) is convex.
Using \(\ResidualCone(z^k)\to0\) and boundedness of \(\lambda^k\), we obtain
\begin{equation}\label{eq:normalized-stationarity-bound}
 g(x^k)+(\lambda^k)^\top\ell(x^k)
 \le g(0)+(\lambda^k)^\top\ell(0)
       +\ip{\ResidualCone(z^k)}{x^k}
 =o(\rho_k).
\end{equation}
Affine lower bounds for \(g\) and each \(\ell_i\) show that
\(g(x^k)/\rho_k\) and \(\ell_i(x^k)/\rho_k\) are bounded below.
Since \(\lambda^k\) is bounded and nonnegative, each weighted term
\(\lambda_i^k\ell_i(x^k)/\rho_k\) is also bounded below.
Their sum with \(g(x^k)/\rho_k\) is bounded above by
\eqref{eq:normalized-stationarity-bound}, so each term is bounded above.
If \(\lambda_i^\infty>0\), then \(\lambda_i^k\) stays bounded away from zero,
and hence \(\ell_i(x^k)/\rho_k\) is bounded above.

\smallskip\noindent\textit{Step 3. Loss bounds.}\quad
Suppose some \(\ell_i(x^k)/\rho_k\) is unbounded above.
Since there are finitely many coordinates and all ratios are bounded below,
we can pass to a further subsequence and find a nonempty set \(S\) such that
\[
 \frac{\ell_i(x^k)}{\rho_k}\to+\infty\quad(i\in S),\qquad
 \sup_k\frac{|\ell_j(x^k)|}{\rho_k}<\infty\quad(j\notin S).
\]
Step~2 gives \(\lambda_i^\infty=0\) for \(i\in S\), so \(p_i^k\to0\) on \(S\).
On the other hand, projection optimality requires \(p^k\) to maximize
\(\ip{\ell(x^k)+e^k}{p}\) over \(C\).

Choose a fixed \(c\in C\) with \(c_i>0\) for all \(i\in S\).
Such a point is obtained by averaging feasible points, one with a positive
\(i\)th coordinate for each \(i\in S\).
For all large \(k\), \(c_i-p_i^k\ge c_i/2\) and
\(\ell_i(x^k)+e_i^k>0\) on \(S\).
Outside \(S\), the coefficients are \(O(\rho_k)\), and \(c-p^k\) is bounded.
Thus
\[
 \ip{\ell(x^k)+e^k}{c-p^k}
 \ge \frac12\sum_{i\in S}c_i\bigl(\ell_i(x^k)+e_i^k\bigr)-O(\rho_k).
\]
After division by \(\rho_k\), the right-hand side tends to \(+\infty\),
contradicting the maximizing property of \(p^k\).
Therefore every \(\ell_i(x^k)/\rho_k\) is bounded above. Together with
the lower bounds from Step~2, this gives \(\norm{\ell(x^k)}=O(\rho_k)\).

\smallskip\noindent\textit{Step 4. Contradiction.}\quad
Projection optimality, maximized over \(C\), and \(p^k=\lambda^k-e^k\) give
\[
 \Phi(x^k)\le g(x^k)+(\lambda^k)^\top\ell(x^k)
 -(e^k)^\top\ell(x^k)+\operatorname{diam}(C)\norm{e^k}.
\]
Since \(e^k\to0\) and \(\norm{\ell(x^k)}=O(\rho_k)\), the last two terms
are \(o(\rho_k)\). By \eqref{eq:normalized-stationarity-bound},
\(\limsup_k\Phi(x^k)/\rho_k\le0\).

\Needspace{5\baselineskip}
On the other hand, the nonempty compact minimum set of the continuous convex
function \(\Phi\) makes all its sublevel sets bounded
\citep[Corollary~8.7.1, p.~70]{Rockafellar1970ConvexAnalysis}.
Choose \(\widehat x\in\argmin\Phi\) and \(R>0\) so that
\(\{x:\Phi(x)\le\Phi(\widehat x)+1\}\) lies strictly inside the ball
of radius \(R\) centered at \(\widehat x\).
For \(\norm{x-\widehat x}\ge R\), compare \(x\) with the point at distance
\(R\) on the same ray from \(\widehat x\). Convexity gives
\[
 \Phi(x)\ge\Phi(\widehat x)+\frac{\norm{x-\widehat x}}{R}.
\]
Since \(\norm{x^k-\widehat x}/\rho_k\to1\), we obtain
\(0<1/R\le\liminf_k\Phi(x^k)/\rho_k\le0\), a contradiction.
\qedhere
\end{proof}

Equivalently, a sequence with nonnegative dual variables and vanishing residual is
bounded.

The primal solution set \(\argmin\Phi\) is nonempty and compact
whenever \(\Phi\) is coercive.
If \(H(x^*,\lambda^*)\succ0\) at some \(z^*=(x^*,\lambda^*)\in\ZC\),
then Theorem~\ref{thm:ambient-error-bounds}\emph{(a)} gives the stronger
conclusion \(\argmin\Phi=\{x^*\}\).

\section{Residual-Scaled Dual Face Correction}
\label{sec:residual-face-geometry}
\label{sec:hs-correction}
The error bounds control distance to the solution set, but the selected
Jacobian matrix may still be singular nearby when the dual solution is nonunique.
We adjust the dual variable before the Newton solve.

A simple example illustrates the idea. Let \(C=\Delta_2\), \(g(x)=x^2/2\), and
\(\ell_1(x)=\ell_2(x)=x\). Then the primal objective is \(\Phi(x)=x^2/2+x\),
with minimizer \(x^*=-1\). For every \(\lambda\in\Delta_2\),
\(\projC(\lambda+x\mathbf1)=\lambda\), so
\(\ResidualC(x,\lambda)=(x+1,0,0)\), independently of the allocation of dual weights.
The Jacobian matrices selected using the minimal-face projectors at two such dual variables are
\[
 \lambda=(\tfrac12,\tfrac12):\quad
 J=\begin{bmatrix}1&1&1\\0&\tfrac12&\tfrac12\\0&\tfrac12&\tfrac12\end{bmatrix},
 \qquad
 \lambda=(1,0):\quad
 J=\begin{bmatrix}1&1&1\\0&1&0\\0&0&1\end{bmatrix}.
\]
The first matrix is singular, whereas the second is invertible.
Thus moving from the interior of the line segment to an endpoint yields an invertible
Jacobian matrix while keeping \(x\) and the full residual unchanged.

In general, it may be impossible to adjust the dual variable at fixed
\(x\) without changing the residual. Even when the selected Jacobian matrix is invertible,
its inverse norm can be large if there is a tangent direction along which
the residual changes very little per unit step. Our correction moves the
projected point along such directions to lower-dimensional faces. It preserves
the projection residual and limits the change in the stationarity residual
to a constant multiple of the current residual norm.

\subsection{Construction of the dual face correction}
\label{subsec:face-reduce}

In the preceding example, the dual variable is itself the projected point and can move
directly within \(C\). A general iterate need not have this property.
Fix a point \(z=(x,\lambda)\in\R^d\times\R^m\), and set
\begin{equation}\label{eq:rrc-projection-decomposition}
 p:=\projC(\lambda+\ell(x)),\qquad e:=\lambda-p,
 \qquad a:=\ell(x)+e=(\lambda+\ell(x))-p.
\end{equation}
Projection optimality gives \(a\in N_C(p)\), so
\(a^\top q\le a^\top p\) for every \(q\in C\). Thus \(p\) lies in the exposed face
\(\mathcal F(a):=\argmax_{q\in C}a^\top q\).
To correct the dual variable, we move the projected point from \(p\)
to \(q\in\mathcal F(a)\) while keeping \(x\) and \(e\) fixed. This shifts the dual variable from
\(\lambda=p+e\) to \(q+e\), which may lie outside \(C\).
Since \(a\in N_C(q)\), \(q\) is the projection of \(q+a\) onto \(C\).
Using \(a=e+\ell(x)\), we obtain
\begin{equation}\label{eq:rrc-projection-equivalence}
 \projC(q+e+\ell(x))=\projC(q+a)=q,
 \qquad \ResidualCtwo(x,q+e)=e.
\end{equation}
Thus the projection component of the residual is invariant, whereas
\begin{equation}\label{eq:rrc-stationarity-change}
 \ResidualCone(x,q+e)-\ResidualCone(x,\lambda)
 =\nabla\ell(x)(q-p).
\end{equation}

Let \(q\) denote the current projected point, initially \(q=p\).
We consider moving \(q\) within the minimal face \(\mathcal F=\mathcal F_{\min}(q)\) containing it.
Since \(\mathcal F\subseteq\mathcal F(a)\), \eqref{eq:rrc-projection-equivalence}
and \eqref{eq:rrc-stationarity-change} hold for every \(q\in\mathcal F\).
A step of length \(\alpha\) along a unit direction \(d\in\parsp\mathcal F\)
changes the primal stationarity residual by \(\alpha\nabla\ell(x)d\).
Let \(P\) be the orthogonal projector onto
 \(\parsp\mathcal F\), as in \eqref{eq:all-active-projector}.
For a unit  direction \(d\in\parsp\mathcal F\), the identity \(Pd=d\) and
\eqref{eq:general-newton-matrix} give
\[
 J((x,q+e);P)\begin{bmatrix}0\\d\end{bmatrix}
 =\begin{bmatrix}\nabla\ell(x)d\\0\end{bmatrix}.
\]
Thus \(\nabla\ell(x)d=0\) makes the current Jacobian singular.
If it is nonsingular, its inverse norm is at least \(1/\norm{\nabla\ell(x)d}\).
Choosing a direction that minimizes \(\norm{\nabla\ell(x)d}\) therefore detects
null or near-null directions of the selected Jacobian matrix while minimizing the residual change per unit step.

For a nonempty face \(\mathcal F\) of \(C\), define the smallest singular value
of \(\nabla\ell(x)\) restricted to \(\parsp\mathcal F\) by
\begin{equation}\label{eq:rrc-tangent-singular-value}
 \gamma_x(\mathcal F):=
 \begin{cases}
 \displaystyle\min_{d\in\parsp\mathcal F,\ \norm d=1}
 \norm{\nabla\ell(x)d},&\dim\mathcal F>0,\\[2mm]
 +\infty,&\dim\mathcal F=0.
 \end{cases}
\end{equation}
If \(\dim\mathcal F>0\) and the columns of \(V\) form any orthonormal basis of
\(\parsp\mathcal F\), then
\(\gamma_x(\mathcal F)=\min_{\norm v=1}\norm{\nabla\ell(x)Vv}\).
Hence \(\gamma_x(\mathcal F)>0\) exactly when \(\nabla\ell(x)V\) has full column rank.
When \(H(x,q+e)\succ0\), the selected Jacobian matrix \(J((x,q+e);P)\) is nonsingular
if and only if \(\gamma_x(\mathcal F)>0\), as shown by Lemma~\ref{lem:rrc-representative-core-saddle}
in Section~\ref{subsec:rrc-uniform-invertibility}.

Algorithm~\ref{alg:rrc-face-reduce} summarizes the dual face correction.
Throughout each call, the threshold \(\kappa_{\rm c}r\) is fixed, where \(\kappa_{\rm c}>0\)
and \(r=\norm{\ResidualC(z)}>0\) is the residual norm at the input \(z\).
At a vertex, the correction stops.
On a positive-dimensional face \(\mathcal F\), we choose a unit tangent direction
\(d\) attaining \(\gamma_x(\mathcal F)\). If \(\gamma_x(\mathcal F)>\kappa_{\rm c}r\),
we stop. Otherwise, we find the boundary points
\(q^+\) and \(q^-\) reached from \(q\) along \(d\) and \(-d\), respectively,
and move to the nearer one, choosing \(q^+\) if the two endpoints are equally far from \(q\).

The selected endpoint lies in the relative interior of a proper
subface of \(\mathcal F\); If \(d\) belonged to the tangent space of this subface,
we could extend the step beyond the endpoint, contradicting maximality.
We repeat the test on the new face because other null or near-null directions
may remain. 
To bound the residual change, let \(\alpha\) be the distance
from \(q\) to either boundary point.
Both \(q\) and that endpoint belong to \(C\), so \(\alpha\le\operatorname{diam}(C)\).
By the test in line~\ref{algline:face_stop}, any step taken satisfies
\(\gamma_x(\mathcal F)\le\kappa_{\rm c}r\). Hence the change in \(\ResidualCone\) has norm
\begin{equation}\label{eq:rrc-single-step-perturbation}
 \norm{\alpha\nabla\ell(x)d}
 =\alpha\gamma_x(\mathcal F)
 \le\operatorname{diam}(C)\,\kappa_{\rm c}r.
\end{equation}
By \eqref{eq:rrc-projection-equivalence}, \(\ResidualCtwo\) stays fixed,
so \eqref{eq:rrc-single-step-perturbation} bounds the change in the full residual \(\ResidualC\)
for either endpoint. We choose the nearer endpoint because the shorter step tends to zero
near the reference solutions used in the convergence proof.

\begin{algorithm}[H]
\floatname{algorithm}{Algorithm}
\caption{Dual face correction}
\label{alg:rrc-face-reduce}
\begingroup
\small
\renewcommand{\algorithmicrequire}{\textbf{Input:}}
\renewcommand{\algorithmicensure}{\textbf{Output:}}
\algrenewcommand\algorithmicwhile{\textbf{while}}
\algrenewcommand\algorithmicdo{\textbf{do}}
\algrenewcommand\algorithmicif{\textbf{if}}
\algrenewcommand\algorithmicthen{\textbf{then}}
\algrenewcommand\algorithmicfunction{\textbf{function}}
\algrenewcommand\algorithmicend{\textbf{end}}
\algrenewcommand\algorithmicreturn{\textbf{return}}
\algrenewcommand\algorithmicindent{1.05em}
\algtext*{EndIf}
\algtext*{EndWhile}
\begin{algorithmic}[1]
\setlength{\itemsep}{0pt}
\setlength{\parsep}{0pt}
\Require Feasible point \(z=(x,\lambda)\in\Omega_C\), residual norm
\(r=\norm{\ResidualC(z)}>0\), and correction scale \(\kappa_{\rm c}>0\).
\Ensure \((\bar q,\bar\lambda,\bar P,\bar\gamma)\): corrected projection point,
dual variable, minimal-face projector, and the value \(\bar\gamma=\gamma_x(\mathcal F_{\min}(\bar q))\).
\Function{FaceReduce}{\(z,r,\kappa_{\rm c}\)}
\State \(p\gets\projC(\lambda+\ell(x))\), \(e\gets\lambda-p\),
\(a\gets\ell(x)+e\), and \(q\gets p\).
\While{true}
 \State \(\mathcal F\gets\mathcal F_{\min}(q)\); form an orthonormal basis matrix
 \(V\) for \(\parsp\mathcal F\).
 \If{\(V\) has no columns}
  \State \Return \((q,q+e,0,+\infty)\).
 \EndIf
 \State Compute \(\gamma=\min_{\norm v=1}\norm{\nabla\ell(x)Vv}\); choose any unit minimizer
 \(v_{\min}\), and set \(d\gets Vv_{\min}\). \label{algline:face_direction}
 \If{\(\gamma>\kappa_{\rm c}r\)} \label{algline:face_stop}
  \State \Return \((q,q+e,VV^\top,\gamma)\).
 \EndIf
 \State \(\alpha_\pm\gets\max\{\alpha\ge0:q\pm\alpha d\in\mathcal F\}\),
 \(q^\pm\gets q\pm\alpha_\pm d\). \label{algline:face_maximal_step}
 \State Set \(q\gets q^+\) if \(\alpha_+\le\alpha_-\),
 and \(q\gets q^-\) otherwise. \label{algline:face_update}
\EndWhile
\EndFunction
\end{algorithmic}
\endgroup
\end{algorithm}

\subsection{Finite termination and residual control}
\label{subsec:rrc-residual-control}

Before bounding the change in the residual over the entire correction,
we identify exactly which changes in the dual variable leave it unchanged. The identities
\eqref{eq:rrc-projection-equivalence} and
\eqref{eq:rrc-stationarity-change} give the following characterization.

\begin{proposition}
\label{prop:rrc-residual-preserving-multipliers}
With \(p,e,a\) defined by \eqref{eq:rrc-projection-decomposition},
\begin{equation}\label{eq:rrc-projection-residual-level-set}
 \bigl\{\widetilde\lambda\in\R^m:
 \ResidualCtwo(x,\widetilde\lambda)=\ResidualCtwo(x,\lambda)\bigr\}
 =\mathcal F(a)+e.
\end{equation}
Moreover,
\begin{equation}\label{eq:rrc-full-residual-level-set}
 \bigl\{\widetilde\lambda\in\R^m:
 \ResidualC(x,\widetilde\lambda)=\ResidualC(x,\lambda)\bigr\}
 =\bigl\{q+e:q\in\mathcal F(a),\ \nabla\ell(x)(q-p)=0\bigr\}.
\end{equation}
\end{proposition}

\begin{proof}
For \(\widetilde\lambda\in\R^m\), set \(q:=\widetilde\lambda-e\).
Projection optimality gives
\[
 \ResidualCtwo(x,\widetilde\lambda)=e
 \quad\Longleftrightarrow\quad q=\projC(q+a)
 \quad\Longleftrightarrow\quad q\in\mathcal F(a).
\]
Since \(\widetilde\lambda=q+e\), this proves
\eqref{eq:rrc-projection-residual-level-set}. For such a point,
\eqref{eq:rrc-stationarity-change} gives
\(\ResidualCone(x,\widetilde\lambda)-\ResidualCone(x,\lambda)
=\nabla\ell(x)(q-p)\), which proves
\eqref{eq:rrc-full-residual-level-set}.
\qedhere
\end{proof}

\begin{proposition}
\label{prop:rrc-residual-budget}
Let $\bar{q}$ and $\bar{\lambda}$ be the output of Algorithm~\ref{alg:rrc-face-reduce}.
Let \(D_C:=\operatorname{diam}C\) and \(d_C:=\dim C\). Then every point \(q_j\)
generated by Algorithm~\ref{alg:rrc-face-reduce} belongs to
\(\mathcal F(a)\). Every face-reduction step strictly decreases the
minimal-face dimension, so the algorithm terminates after at most
\(\dim\mathcal F(a)\) such steps. Moreover, its output satisfies
\[
\ResidualCtwo(x,\bar\lambda)=\ResidualCtwo(x,\lambda),\qquad
\norm{\nabla\ell(x)(\bar q-p)}\le d_CD_C\kappa_{\rm c}r,\qquad
\norm{\ResidualC(x,\bar\lambda)}\le(1+d_CD_C\kappa_{\rm c})r.
\]
\end{proposition}

\begin{proof}
We start at \(q_0=p\) and write \(q_{j+1}\) for the endpoint
chosen in a face-reduction step from \(q_j\).
Suppose \(q_j\in\mathcal F(a)\), and set
\(\mathcal F_j:=\mathcal F_{\min}(q_j)\). Since \(\mathcal F(a)\) is a
face containing \(q_j\), minimality gives
\(\mathcal F_j\subseteq\mathcal F(a)\). Hence
\(q_{j+1}\in\mathcal F_j\subseteq\mathcal F(a)\), and induction from
\(q_0=p\) proves the first claim. Moreover,
\(q_j\in\ri\mathcal F_j\). A nonzero direction in \(\parsp\mathcal F_j\) therefore admits a positive step in both signs.
Compactness makes the maximal steps finite, and maximality places the selected
endpoint on \(\operatorname{rbd}\mathcal F_j\). Thus
\(\mathcal F_{j+1}\subsetneq\mathcal F_j\), which proves finite termination
and the bound on the number of steps.

Let \(N\) be the number of face-reduction steps. At step \(j\), orient
\(d_j\) toward the selected endpoint and let \(\alpha_j\ge0\) be the
corresponding step length, so
\(q_{j+1}=q_j+\alpha_jd_j\). Since \(\norm{d_j}=1\) and both endpoints
belong to \(C\), one has \(\alpha_j\le D_C\).
By the direction selection and stopping rule in
lines~\ref{algline:face_direction}--\ref{algline:face_stop} of Algorithm~\ref{alg:rrc-face-reduce},
every face-reduction step taken satisfies
\(\norm{\nabla\ell(x)d_j}=\gamma_x(\mathcal F_j)\le\kappa_{\rm c}r\).
Moreover, \(N\le\dim\mathcal F(a)\le d_C\). Since
\(\bar q-p=\sum_{j=0}^{N-1}\alpha_jd_j\),
\[
 \norm{\nabla\ell(x)(\bar q-p)}
 \le\sum_{j=0}^{N-1}\alpha_j\norm{\nabla\ell(x)d_j}
 {\overset{\eqref{eq:rrc-single-step-perturbation}}{\le}N D_C\kappa_{\rm c}r}
 \le d_C D_C\kappa_{\rm c}r.
\]
Together with \eqref{eq:rrc-projection-equivalence} and
\eqref{eq:rrc-stationarity-change}, the last estimate proves the projection
identity and residual bound.\qedhere
\end{proof}

\subsection{Uniform invertibility near the solution set}
\label{subsec:rrc-uniform-invertibility}

Proposition~\ref{prop:rrc-residual-budget} bounds the residual norm
after correction by a constant multiple of \(r\). We now give conditions under which
the corrected Jacobian matrix has a uniformly bounded inverse near the solution set,
even as the stopping threshold \(\kappa_{\rm c}r\) tends to zero.
The next lemma first reduces the
Jacobian matrix to a smaller block by separating directions parallel to the
current face from the remaining dual directions.

\begin{lemma}
\label{lem:rrc-representative-core-saddle}
Let \(z=(x,\lambda)\),
\(q:=\projC(\lambda+\ell(x))\), and
\(\mathcal F:=\mathcal F_{\min}(q)\). Let \(V\) have orthonormal columns
spanning \(\parsp\mathcal F\), with no columns when \(\mathcal F\) is a
vertex, and set \(P:=VV^\top\), \(H:=H(x,\lambda)\), and
\(A:=\nabla\ell(x)V\).
Then
\(P=P_C(\lambda+\ell(x))
\in\mathcal P_C^{\rm HS}(\lambda+\ell(x))\), and
\begin{equation}\label{eq:rrc-representative-core}
 J(z;P)\text{ is nonsingular}
 \quad\Longleftrightarrow\quad
 \begin{bmatrix}H&A\\-A^\top&0\end{bmatrix}
 \text{ is nonsingular}.
\end{equation}
If \(H\succ0\), these conditions are equivalent to \(A\) having full column rank.
\end{lemma}

\begin{proof}
Lemma~\ref{lem:rrc-all-active-hs} gives membership in the Han--Sun family.
Separate the dual directions parallel to the face from the remaining
directions. In these coordinates, \(J(z;P)\) is block upper
triangular, with the smaller block in \eqref{eq:rrc-representative-core}
and an identity block on the diagonal. When \(H\succ0\), block elimination
gives the stated rank condition.
Appendix~\ref{app:corrected-saddle-inverse} gives the calculation and inverse formula.
\qedhere
\end{proof}

The following example shows that nonsingularity at each point does not
ensure a uniform inverse bound near the solution set.

\begin{example}
\label{ex:rrc-extreme-not-uniform}
Let \(C=\Delta_2\), \(g(x)=\tfrac12x^2\),
\(\ell_1(x)=\tfrac12x^2\), \(\ell_2(x)=0\), and
\(\lambda=(\tfrac12,\tfrac12)\). Recall \(z=(x,\lambda)\).
For sufficiently small \(x\ne0\), preserving the full residual at fixed
\(x\) leaves the projected point unchanged.
The selected Jacobian matrix is nonsingular, but
\[
 \norm{J(z;P_C(\lambda+\ell(x)))^{-1}}=\Theta(|x|^{-2}),
 \qquad r:=\norm{\ResidualC(z)}=\Theta(|x|).
\]
For any sufficiently large fixed \(\kappa_{\rm c}\),
Algorithm~\ref{alg:rrc-face-reduce} moves the projected point to a vertex
when \(x\) is sufficiently small.
The  norm of the inverse of the corrected Jacobian matrix is uniformly bounded, and the residual
perturbation is \(O(r)\).
The calculation is given in Appendix~\ref{app:example-calculation}.
\hfill\qedsymbol
\end{example}

Fix  \(z^*=(x^*,\lambda^*)\in\ZC\) and suppose
Assumptions~\ref{ass:baseline} and \ref{ass:uniform-solution-curvature} hold.
By Theorem~\ref{thm:ambient-error-bounds}\emph{(b)},
\(\ZC=\{x^*\}\times\Lambda^*\) is compact and the uniform error bound
\eqref{eq:uniform-ambient-eb} holds.
Define \(\mathcal F^*:=\argmax_{q\in C}\ell(x^*)^\top q\).
By \eqref{eq:optimal-dual-set},
\(\Lambda^*=\{q\in\mathcal F^*:
 \nabla g(x^*)+\nabla\ell(x^*)q=0\}\).

After shrinking \(\varepsilon\) if necessary, we can choose constants
\(m_H,M_H,M_B,L_B>0\) such that the following bounds hold throughout the
\(\varepsilon\)-neighborhood \(\ZC^\varepsilon\) of the solution set:
\begin{equation}\label{eq:uniform-tube-bounds}
 m_H I\preceq H(x,\lambda)\preceq M_H I,\qquad
 \norm{\nabla\ell(x)}\le M_B,\qquad
 \norm{\nabla\ell(x)-\nabla\ell(x^*)}\le L_B\norm{x-x^*}.
\end{equation}
These bounds follow from continuity of \(H\), uniform
positive definiteness on compact \(\ZC\), and boundedness of the Hessians
of \(\ell_i\) on a compact neighborhood of \(x^*\).
The last inequality follows from the mean-value formula.
All constants are uniform over \(\Lambda^*\).
For the rest of this subsection, let
\(z\in\ZC^\varepsilon\cap\Omega_C\) and \(r=\norm{\ResidualC(z)}>0\).

The next lemma shows that \(\mathcal F(a)\subseteq\mathcal F^*\)
near the solution set and gives bounds on \(\gamma_x(\mathcal F)\) for faces of \(\mathcal F^*\).

\begin{lemma}
\label{lem:local-face-separation}
There exist \(\delta\in(0,\varepsilon]\) and \(\beta>0\)
such that every
\(z\in{\ZC^\delta}\cap\Omega_C\) with
\(0<r\le\delta\) has the following properties.

\emph{(a)} For the vector \(a\) in
\eqref{eq:rrc-projection-decomposition},
\(\mathcal F(a)\subseteq\mathcal F^*\).

\emph{(b)} Let \(\mathcal F\) be a positive-dimensional face of
\(\mathcal F^*\). If \(\nabla\ell(x^*)\) is not
injective on \(\parsp\mathcal F\), then
\(\gamma_x(\mathcal F)\le L_B\kappa_{\rm EB}r\).
If it is injective on this space, then \(\gamma_x(\mathcal F)\ge\beta\).
For a vertex \(\mathcal F\), we use the convention \(\gamma_x(\mathcal F)=+\infty\).
\end{lemma}

\begin{proof}
The error bound gives \(\norm{x-x^*}\le\kappa_{\rm EB}r\), while the
projection residual gives \(\norm e\le r\). Consequently,
\(a=\ell(x^*)+O(r)\), uniformly in the stated neighborhood. If
\(\mathcal F^*=C\), part~\emph{(a)} follows directly. Otherwise, the finite
vertex set of \(C\) has a positive linear objective gap between the vertices in
\(\mathcal F^*\) and the remaining vertices. This gap persists for all
sufficiently small \(r\), so every maximizer of \(a^\top q\) lies in
\(\mathcal F^*\).

Suppose next that \(\nabla\ell(x^*)\) is not injective on
\(\parsp\mathcal F\). Choose a unit vector
\(d\in\parsp\mathcal F\cap\ker \nabla\ell(x^*)\). Then
\[
 \gamma_x(\mathcal F)
 \le\norm{[\nabla\ell(x)-\nabla\ell(x^*)]d}
 \le L_B\norm{x-x^*}
 \le L_B\kappa_{\rm EB}r.
\]
There are only finitely many faces of \(\mathcal F^*\). On every
positive-dimensional face where \(\nabla\ell(x^*)\) is injective,
\(\gamma_{x^*}(\mathcal F)\) is positive, so these values have a positive
common lower bound. Continuity of \(\nabla\ell(x)\) preserves half of this bound for
all nearby \(x\). If no such face exists, the injective case in
part~\emph{(b)} does not arise. Reducing \(\delta\) makes this estimate and
part~\emph{(a)} hold in the same neighborhood.
\qedhere
\end{proof}

\Needspace{5\baselineskip}
We now use these estimates to locate an optimal dual variable on the
returned face and to give a sufficient condition for the corrected Jacobian matrix
to have a uniformly bounded inverse.

{
\begin{theorem}[Returned face and bound on the inverse Jacobian]
\label{thm:rrc-rank-recovery}
Suppose Assumption~\ref{ass:baseline} holds. Fix 
\(z^*=(x^*,\lambda^*)\in\ZC\) for which
Assumption~\ref{ass:uniform-solution-curvature} holds.
For every fixed \(c\ge0\), there exist
\(\delta,C_{\rm loc},\beta,M_J>0\) such that the following holds. Let
\(z=(x,\lambda)\in\ZC^\delta\cap\Omega_C\) satisfy
\(0<r=\norm{\ResidualC(z)}\le\delta\), use the decomposition in
\eqref{eq:rrc-projection-decomposition}, and choose
\(\bar q\in\mathcal F(a)\) with
\(\norm{\nabla\ell(x)(\bar q-p)}\le cr\). Set
\(\bar\lambda:=\bar q+e\), \(\bar{\mathcal F}:=\mathcal F_{\min}(\bar q)\),
and \(\bar z:=(x,\bar\lambda)\).

\emph{(a)} The projection residual is unchanged, and there is
\(\lambda^\sharp\in\bar{\mathcal F}\cap\Lambda^*\) such that
\[
 \bar{\mathcal F}\subseteq\mathcal F^*,\qquad
 \ResidualCtwo(\bar z)=\ResidualCtwo(z),\qquad
 \norm{\ResidualC(\bar z)}
 +\norm{\bar z-(x^*,\lambda^\sharp)}\le C_{\rm loc}r.
\]

\emph{(b)} If \(\bar{\mathcal F}\) is a vertex or \(\nabla\ell(x^*)\) is injective on
\(\parsp\bar{\mathcal F}\), then
\(\bar{\mathcal F}\cap\Lambda^*=\{\lambda^\sharp\}\), and
\[
 \gamma_x(\bar{\mathcal F})\ge\beta,\qquad
 \norm{\bigl[J(\bar z;\Pi_{\parsp\bar{\mathcal F}})\bigr]^{-1}}
 \le M_J.
\]
\end{theorem}

\begin{proof}
\emph{(a)} Lemma~\ref{lem:local-face-separation}\emph{(a)} gives
\(\bar{\mathcal F}\subseteq\mathcal F(a)\subseteq\mathcal F^*\).
The projection identities give \(\ResidualCtwo(\bar z)=e\) and
\(\norm{\ResidualC(\bar z)}\le(1+c)r\).
The error bound at the input gives \(\norm{x-x^*}=O(r)\), while
\(\norm e\le r\). Since \(\bar q\in C\) and \(\bar\lambda=\bar q+e\),
compactness of \(C\) and local Lipschitz continuity of the gradients give
\[
 \nabla g(x^*)+\nabla\ell(x^*)\bar q
 =\ResidualCone(\bar z)+O(r)=O(r).
\]
As \(\bar q\in\mathcal F^*\), Hoffman's bound gives
\(\dist(\bar q,\Lambda^*)=O(r)\).

There are only finitely many faces of \(\mathcal F^*\).
Those disjoint from \(\Lambda^*\) stay a positive distance away, so none
can contain \(\bar q\) when \(r\) is small.
Thus \(\bar{\mathcal F}\cap\Lambda^*\ne\varnothing\).
Applying Hoffman's bound on this face gives
\(\lambda^\sharp\in\bar{\mathcal F}\cap\Lambda^*\) with
\(\norm{\bar q-\lambda^\sharp}=O(r)\).
We may take a common constant over the finitely many faces.
Together with \(\bar\lambda=\bar q+e\) and the primal distance bound,
this proves part~\emph{(a)}.

\emph{(b)} The difference of two optimal dual variables in
\(\bar{\mathcal F}\) lies in \(\parsp\bar{\mathcal F}\) and is mapped to zero by
\(\nabla\ell(x^*)\). Injectivity therefore gives uniqueness;
at a vertex, uniqueness is immediate.
On the positive-dimensional faces covered by part~\emph{(b)},
Lemma~\ref{lem:local-face-separation}\emph{(b)} gives
\(\gamma_x(\bar{\mathcal F})\ge\beta>0\).
For sufficiently small \(r\), part~\emph{(a)} places \(\bar z\) in the
neighborhood where \eqref{eq:uniform-tube-bounds} holds.
These bounds and the lower bound on \(\gamma_x\) give the inverse estimate
by Appendix~\ref{app:corrected-saddle-inverse}.
At a vertex, \(\gamma_x=+\infty\) and \(J(\bar z;0)\) is block triangular,
so the same bounds apply. Choosing a common sufficiently small
neighborhood proves part~\emph{(b)}.
\qedhere
\end{proof}

We now verify that the output of Algorithm~\ref{alg:rrc-face-reduce}
satisfies the uniform inverse bound in Theorem~\ref{thm:rrc-rank-recovery}\emph{(b)}.
Fix \(\kappa_{\rm c}>L_B\kappa_{\rm EB}\)%
, set \(c=d_CD_C\kappa_{\rm c}\),
and suppose that the input satisfies the local bounds in
Theorem~\ref{thm:rrc-rank-recovery} for this choice of \(c\). By
Proposition~\ref{prop:rrc-residual-budget}%
, Algorithm~\ref{alg:rrc-face-reduce} terminates with
\(\bar q\in\mathcal F(a)\) and
\(\norm{\nabla\ell(x)(\bar q-p)}\le cr\).
 Hence Theorem~\ref{thm:rrc-rank-recovery}\emph{(a)}
applies and, in particular, \(\bar{\mathcal F}\subseteq\mathcal F^*\).

If the returned face \(\bar{\mathcal F}\) is a vertex,
Theorem~\ref{thm:rrc-rank-recovery}\emph{(b)} applies directly. Otherwise,
the stopping test gives \(\gamma_x(\bar{\mathcal F})>\kappa_{\rm c}r\).
If 
\(\nabla\ell(x^*)\) were not injective on \(\parsp\bar{\mathcal F}\),
Lemma~\ref{lem:local-face-separation}\emph{(b)}  would give
\[
 \gamma_x(\bar{\mathcal F})\le L_B\kappa_{\rm EB}r<\kappa_{\rm c}r,
\]
contradicting the stopping test.
Thus, in either case, Theorem~\ref{thm:rrc-rank-recovery}\emph{(b)}
yields \(\norm{J(\bar z;\bar P)^{-1}}\le M_J\), where \(\bar P=\Pi_{\parsp\bar{\mathcal F}}\).
}

\subsection{Corrected Newton trial and quadratic accuracy}
\label{subsec:corrected-newton-trial}

We now use the face correction developed above to construct a Newton trial
point. Algorithm~\ref{alg:fc-newton-trial} attempts a Newton step from the
corrected point. If the step succeeds, a dual projection yields a feasible
trial point for the acceptance test in Section~\ref{sec:global-algorithm}.
We assume that the linear solver finds a direction satisfying the tolerance
in line~\ref{algline:trial_solve} whenever the corrected Jacobian matrix is
nonsingular.

\begin{algorithm}[H]
\caption{Face-corrected Newton trial}
\label{alg:fc-newton-trial}
\begingroup
\small

\renewcommand{\algorithmicrequire}{\textbf{Input:}}
\renewcommand{\algorithmicensure}{\textbf{Output:}}
\algrenewcommand\algorithmicindent{1.05em}
\algtext*{EndIf}
\begin{algorithmic}[1]
\setlength{\itemsep}{0pt}
\setlength{\parsep}{0pt}
\Require Feasible point \(z=(x,\lambda)\in\Omega_C\), residual norm
\(r=\norm{\ResidualC(z)}>0\), correction scale \(\kappa_{\rm c}>0\),
linear-solve accuracy parameter \(\eta_{\rm c}\ge0\), and face threshold
\(\gamma_{\rm tol}\ge0\).
\Ensure A pair \((\texttt{flag},z^{\rm P})\), with \(\texttt{flag}\in\{\texttt{true},\texttt{false}\}\) and \(z^{\rm P}\in\Omega_C\).
\Function{FCNewtonTrial}{\(z,r,\kappa_{\rm c},\eta_{\rm c},\gamma_{\rm tol}\)}
 \State \((\bar q,\bar\lambda,\bar P,\bar\gamma)\gets\)
 \Call{FaceReduce}{\(z,r,\kappa_{\rm c}\)}
 \quad (Algorithm~\ref{alg:rrc-face-reduce}).
 \If{\(\bar\gamma\le\gamma_{\rm tol}\)} \label{algline:trial_face_test}
  \State \Return \((\texttt{false},z)\).
 \EndIf
 \State \(\bar z\gets(x,\bar\lambda)\), \(\bar J\gets J(\bar z;\bar P)\).
 \State 
 Compute an approximate solution \(d\) of
 \(\bar Jd=-\ResidualC(\bar z)\) satisfying
 \(\norm{\bar Jd+\ResidualC(\bar z)}\le\eta_{\rm c}r^2\). \label{algline:trial_solve}
 \If{no such direction is obtained}
  \State \Return \((\texttt{false},z)\).
 \EndIf
 \State \(z^{\rm N}=(x^{\rm N},\lambda^{\rm N})\gets\bar z+d\).
 \State \(z^{\rm P}\gets
 (x^{\rm N},\projC(\lambda^{\rm N}+\ell(x^{\rm N})))\). \label{algline:newton_update}
 \State \Return \((\texttt{true},z^{\rm P})\).
\EndFunction
\end{algorithmic}
\endgroup
\end{algorithm}

To quantify the accuracy of a successful trial, we impose the following
local smoothness assumption.

\begin{assumption}\label{ass:local-lipschitz-hessians}
Let \(x^*\) be a minimizer of problem~\eqref{eq:general-problem}.
There exist an open neighborhood \(\mathcal U_x\) of  \(x^*\) and \(L_{\rm H}>0\) such that, for every
\(f\in\{g,\ell_1,\ldots,\ell_m\}\),
\[
 \norm{\nabla^2f(x)-\nabla^2f(y)}\le L_{\rm H}\norm{x-y}
 \qquad(x,y\in\mathcal U_x).
\]
\end{assumption}

Under Assumption~\ref{ass:local-lipschitz-hessians}, the first
residual block \(\ResidualCone\) has a locally Lipschitz continuous Jacobian.
Together with the piecewise affine structure of \(\projC\) and
the twice continuous differentiability of \(\ell\), this implies
that \(\ResidualC\) is strongly semismooth on
\(\mathcal U_x\times\R^m\).

\begin{proposition}[Quadratic accuracy of the corrected Newton trial]
\label{prop:corrected-newton-trial}
Suppose Assumptions~\ref{ass:baseline},
\ref{ass:uniform-solution-curvature}, and
\ref{ass:local-lipschitz-hessians} hold,
and fix \(c,\eta_{\rm c}\ge0\).
There exist \(\delta,M>0\) with the following property.
Consider any call to Algorithm~\ref{alg:fc-newton-trial} with
\(z\in\ZC^\delta\cap\Omega_C\) and \(0<r\le\delta\).
Suppose its correction output satisfies
\begin{equation}\label{eq:trial-output-conditions}
 \norm{\nabla\ell(x)(\bar q-p)}\le cr,
 \qquad
 \gamma_{x^*}(\bar{\mathcal F})>0,
\end{equation}
where \(\bar{\mathcal F}:=\mathcal F_{\min}(\bar q)\) is the minimal face of \(C\) containing \(\bar q\).
Then \(\bar{\mathcal F}\cap\Lambda^*=\{\lambda^\sharp\}\).
If \(\bar\gamma>\gamma_{\rm tol}\), the call succeeds with
\begin{equation}\label{eq:rrc-quadratic-return}
 {
 \norm{z^{\rm N}-z^\sharp}
 +\norm{z^{\rm P}-z^\sharp}
 +\norm{\ResidualC(z^{\rm N})}
 +\norm{\ResidualC(z^{\rm P})}
 \le Mr^2,}
 \qquad z^\sharp:=(x^*,\lambda^\sharp).
\end{equation}
\end{proposition}

\begin{proof}
Algorithm~\ref{alg:rrc-face-reduce} gives \(\bar q\in\mathcal F(a)\).
Theorem~\ref{thm:rrc-rank-recovery}\emph{(a)--(b)}, applied with
\(c\) from \eqref{eq:trial-output-conditions}, gives the unique
\(\lambda^\sharp\in\bar{\mathcal F}\cap\Lambda^*\).
Write \(\bar z=(x,\bar\lambda)\), \(\bar J=J(\bar z;\bar P)\), and
\(z^\sharp=(x^*,\lambda^\sharp)\). 
By Theorem~\ref{thm:rrc-rank-recovery}\emph{(a)--(b)}, we have
\begin{equation}\label{eq:adaptive-one-step-bounds}
 \bar{\mathcal F}\subseteq\mathcal F^*,\qquad
 \norm{\ResidualC(\bar z)}+\norm{\bar z-z^\sharp}\le C_{\rm loc}r,
 \qquad \norm{\bar J^{-1}}\le M_J.
\end{equation}
Assume \(\bar\gamma>\gamma_{\rm tol}\).
The face test passes, and the nonsingular matrix allows the solver to
meet the prescribed tolerance. We use the following estimate, proved in
Appendix~\ref{app:face-localization-regularity-proofs}.

\begin{claim}\label{claim:corrected-residual-expansion}
Under the conditions above, with \(c\) fixed,
\begin{equation}\label{eq:adaptive-newton-expansion}
 \norm{\ResidualC(\bar z)-\bar J(\bar z-z^\sharp)}=O(r^2),
\end{equation}
uniformly over the admissible corrections.
\end{claim}

Since \(z^{\rm N}=\bar z+d\), we have
\[
 \bar J(z^{\rm N}-z^\sharp)
 =\bigl[\bar Jd+\ResidualC(\bar z)\bigr]
  -\bigl[\ResidualC(\bar z)-\bar J(\bar z-z^\sharp)\bigr].
\]
The first bracket is the error in solving the Newton equation;
its norm is at most \(\eta_{\rm c}r^2\) by
line~\ref{algline:trial_solve} of Algorithm~\ref{alg:fc-newton-trial}.
The second bracket is \(O(r^2)\) by
Claim~\ref{claim:corrected-residual-expansion}.
Multiplying by \(\bar J^{-1}\) and using
\(\norm{\bar J^{-1}}\le M_J\) gives
\[
 \norm{z^{\rm N}-z^\sharp}
 \le M_J\bigl(\eta_{\rm c}r^2+
 \norm{\ResidualC(\bar z)-\bar J(\bar z-z^\sharp)}\bigr)=O(r^2).
\]
Local Lipschitz continuity of \(\ResidualC\) gives
\(\norm{\ResidualC(z^{\rm N})}=O(r^2)\).
Since \(z^{\rm P}-z^{\rm N}=(0,-\ResidualCtwo(z^{\rm N}))\),
we also obtain \(\norm{z^{\rm P}-z^\sharp}=O(r^2)\) and
\(\norm{\ResidualC(z^{\rm P})}=O(r^2)\).
These bounds prove \eqref{eq:rrc-quadratic-return}.
\qedhere
\end{proof}

For a fixed correction scale \(\kappa_{\rm c}>L_B\kappa_{\rm EB}\),
the argument following Theorem~\ref{thm:rrc-rank-recovery} gives
\eqref{eq:trial-output-conditions} locally with \(c=d_CD_C\kappa_{\rm c}\).
In particular, the trial succeeds locally when \(\gamma_{\rm tol}=0\).
The adaptive method below verifies the returned face using a positive,
residual-dependent threshold.

\section{An Adaptive Face-Corrected Semismooth Newton Method}
\label{sec:global-algorithm}
\label{sec:proximal-safeguard}

We combine the corrected Newton trial with a proximal fallback and adapt
the correction scale after rejection.

\subsection{Proximal fallback}
\label{subsec:proximal-fallback}

Let the current point be $z_k$ and $r_k=\norm{\ResidualC(z_k)}$.
Define the set-valued KKT operator for
problem~\eqref{eq:general-problem} as
\[
 \operatorC(x,\lambda):=
 \binom{\nabla g(x)+\nabla\ell(x)\lambda}{-\ell(x)}
 +N_{\Omega_C}(x,\lambda).
\]
At substep \(t\) with center \(y^t=(x^t,\lambda^t)\), we approximately solve
\(0\in\operatorC(y)+\tau^t(y-y^t)\).
Fix \(\tau_{\max}>0\) and a positive summable error sequence
\(\{\varepsilon^t\}_{t\ge0}\). We choose the regularization parameter
\(\tau^t\), tolerance \(\eta^t\), and feasible approximate solution
\(y^{t+1}\) to satisfy
\begin{subequations}\label{eq:ppa-policy-g}
\begin{align}
&0<\tau^t\le\tau_{\max},\qquad
 0<\eta^t\le\tau^t\varepsilon^t,\qquad
 \sum_{t=0}^\infty\varepsilon^t<\infty,
 \label{eq:ppa-parameter-policy}\\
&\operatorname{dist}\!\left(0,\operatorC(y^{t+1})+
 \tau^t(y^{t+1}-y^t)\right)\le\eta^t.
 \label{eq:ppa-subproblem-accuracy}
\end{align}
\end{subequations}
Algorithm~\ref{alg:ppa-fallback} runs until
\(\norm{\ResidualC(y^t)}\le\rho_{\rm P}r_k\), with \(\rho_{\rm P}\in(0,1)\).
Appendix~\ref{app:ppa-details} shows that Armijo gradient descent reaches
the required subproblem accuracy in finitely many iterations under
Assumption~\ref{ass:baseline}.

\begin{algorithm}[H]
\caption{Inexact proximal point fallback initialized at $z_k$}
\label{alg:ppa-fallback}
\begingroup
\small
\renewcommand{\algorithmicrequire}{\textbf{Input:}}
\renewcommand{\algorithmicensure}{\textbf{Output:}}
\algrenewcommand\algorithmicfunction{\textbf{function}}
\algrenewcommand\algorithmicend{\textbf{end}}
\algrenewcommand\algorithmicreturn{\textbf{return}}
\algrenewcommand\algorithmicindent{1.05em}
\begin{algorithmic}[1]
\setlength{\itemsep}{0pt}
\setlength{\parsep}{0pt}
\Require Feasible initial point \(z_k\in\Omega_C\), residual norm \(r_k=\norm{\ResidualC(z_k)}>0\),
residual reduction factor \(\rho_{\rm P}\in(0,1)\), regularization bound \(\tau_{\max}>0\),
and a positive error sequence \(\{\varepsilon^t\}_{t\ge0}\) with \(\sum_{t=0}^{\infty}\varepsilon^t<\infty\).
\Ensure A feasible point \(y^t\) satisfying
\(\norm{\ResidualC(y^t)}\le\rho_{\rm P}r_k\).
\Function{PPAFallback}{\(z_k,r_k,\rho_{\rm P},\tau_{\max},\{\varepsilon^t\}_{t\ge0}\)}

\State $y^0\gets z_k$, $t\gets0$.

\Repeat
    \State Choose \(\tau^t\) and \(\eta^t\) according to
    \eqref{eq:ppa-parameter-policy}.

    \State Compute a feasible \(y^{t+1}\) satisfying
    \eqref{eq:ppa-subproblem-accuracy}.\label{algline:ppa-subproblem}

    \State $t\gets t+1$.

\Until{$\norm{\ResidualC(y^t)}\leq \rho_{\rm P} r_k$.}

\State \Return $y^t$.
\EndFunction
\end{algorithmic}
\endgroup
\end{algorithm}

Under conditions~\eqref{eq:ppa-parameter-policy} and~\eqref{eq:ppa-subproblem-accuracy},
we can apply the inexact proximal point theorem to show that the fallback
reaches its stopping criterion in finitely many substeps.

\begin{proposition}[Proximal fallback convergence]
\label{prop:ppa-fallback-finite-exit}
Suppose Assumption~\ref{ass:baseline} holds and \(\ZC\ne\varnothing\). Let
\(y^0\in\Omega_C\) satisfy \(r(y^0)>0\), and fix
\(\rho_{\rm P}\in(0,1)\). 
Then Algorithm~\ref{alg:ppa-fallback} terminates in finite steps.
\end{proposition}

\subsection{Adaptive Newton method}
\label{sec:adaptive-algorithm}

The sufficient condition \(\kappa_{\rm c}>L_B\kappa_{\rm EB}\)
 used in the local analysis of Algorithm~\ref{alg:rrc-face-reduce} depends on
unknown local constants.
To avoid estimating these constants, we start with any
\(\kappa_{{\rm c},0}>0\) and increase the correction scale after each proximal fallback.
At a point \(z=(x,\lambda)\) with residual norm \(r:=\norm{\ResidualC(z)}>0\),
we use \(\chi(r)\) as the threshold for attempting a Newton step.
Choose \(\chi:(0,\infty)\to(0,\infty)\) satisfying
\begin{equation}\label{eq:adaptive-face-threshold}
 \lim_{r\downarrow0}\chi(r)=0,
 \qquad
 \lim_{r\downarrow0}\frac{r}{\chi(r)}=0.
\end{equation}
For example, one may take \(\chi(r)=a\min\{1,\sqrt r\}\) for any \(a>0\).
Near the solution set, Lemma~\ref{lem:local-face-separation}\emph{(b)}
gives \(\gamma_x(\mathcal F)\le L_B\kappa_{\rm EB}r\) on faces of \(\mathcal F^*\)
with \(\gamma_{x^*}(\mathcal F)=0\), and \(\gamma_x(\mathcal F)\ge\beta>0\) on the remaining faces.
By \eqref{eq:adaptive-face-threshold}, \(L_B\kappa_{\rm EB}r<\chi(r)<\beta\) for all sufficiently small \(r\).
For such \(r\), the returned face \(\bar{\mathcal F}\) satisfies \(\gamma_x(\bar{\mathcal F})>\chi(r)\)
if and only if \(\gamma_{x^*}(\bar{\mathcal F})>0\).

Algorithm~\ref{alg:corrected-ssn-ppa} uses this face test in each Newton trial.
At \(z_k\), we compute the residual norm \(r_k:=\norm{\ResidualC(z_k)}\) and stop if \(r_k\le\varepsilon_{\rm stop}\).
Otherwise, we call \textproc{FCNewtonTrial} with correction scale \(\kappa_{{\rm c},k}\),
face threshold \(\gamma_{\rm tol}=\chi(r_k)\), and a fixed accuracy parameter \(\eta_{\rm c}\ge0\) for the Newton solve.
The threshold \(\kappa_{{\rm c},k}r_k\) determines whether face correction
continues; \(\chi(r_k)\) decides whether to attempt a Newton solve.
 Algorithm~\ref{alg:corrected-ssn-ppa} accepts the
 Newton candidate \(z_k^{\rm P}\) if \textproc{FCNewtonTrial} succeeds
and \(\norm{\ResidualC(z_k^{\rm P})}\le\rho_{\rm N}r_k\), where
\(\rho_{\rm N}\in(0,1)\).
Otherwise, \textproc{PPAFallback} (Algorithm~\ref{alg:ppa-fallback}) starts
from the unchanged \(z_k\) and returns a point satisfying
\(\norm{\ResidualC(z_{k+1})}\le\rho_{\rm P}r_k\).
We increase the correction scale by a factor of
\(\theta_{\rm c}\in(1,\rho_{\rm P}^{-1})\) whenever the proximal fallback is invoked
and keep it unchanged whenever the Newton candidate is accepted.

\begin{algorithm}[H]
\caption{Face-corrected semismooth Newton (FC-SSN-PPA)}
\label{alg:corrected-ssn-ppa}
\begingroup
\small

\renewcommand{\algorithmicrequire}{\textbf{Input:}}
\renewcommand{\algorithmicensure}{\textbf{Output:}}
\algrenewcommand\algorithmicindent{1.05em}
\algtext*{EndIf}
\algtext*{EndFor}
\begin{algorithmic}[1]
\setlength{\itemsep}{0pt}
\setlength{\parsep}{0pt}
\Require Initial point \(z_0=(x_0,\lambda_0)\), stopping tolerance
\(\varepsilon_{\rm stop}\ge0\), parameters \(\kappa_{{\rm c},0}>0\),
\(\eta_{\rm c}\ge0\), \(\rho_{\rm N},\rho_{\rm P}\in(0,1)\),
\(1<\theta_{\rm c}<\rho_{\rm P}^{-1}\), a positive function \(\chi\)
satisfying \eqref{eq:adaptive-face-threshold}, and proximal parameters
\(\tau_{\max},\{\varepsilon^t\}_{t\ge0}\) as in Algorithm~\ref{alg:ppa-fallback}.
\Ensure Feasible iterates \(\{z_k\}\) with the prescribed residual reduction,
and \(\norm{\ResidualC(z_k)}\le\varepsilon_{\rm stop}\) upon termination.
\State Set \(z_0\gets(x_0,\projC(\lambda_0))\).
\For{\(k=0,1,\ldots\)}
 \State \(r_k\gets\norm{\ResidualC(z_k)}\).
 \If{\(r_k\le\varepsilon_{\rm stop}\)}
  \State \Return \(z_k\).
 \EndIf
 \State \((\texttt{flag},z_k^{\rm P})\gets\)
 \Call{FCNewtonTrial}{\(z_k,r_k,\kappa_{{\rm c},k},\eta_{\rm c},\chi(r_k)\)}
 \quad (Algorithm~\ref{alg:fc-newton-trial}). \label{algline:trial_call}
 \Statex \hspace{\algorithmicindent}\(\triangleright\) Algorithm~\ref{alg:rrc-face-reduce} tests \(\gamma>\kappa_{{\rm c},k}r_k\) during face reduction.
 Algorithm~\ref{alg:fc-newton-trial} tests \(\bar\gamma>\chi(r_k)\) before the Newton solve.
 \If{\(\texttt{flag}=\texttt{true}\) and
 \(\norm{\ResidualC(z_k^{\rm P})}\le\rho_{\rm N}r_k\)}
  \State \(z_{k+1}\gets z_k^{\rm P}\),
  \(\kappa_{{\rm c},k+1}\gets\kappa_{{\rm c},k}\).
 \Else
  \State \(\kappa_{{\rm c},k+1}\gets
  \theta_{\rm c}\kappa_{{\rm c},k}\). \label{algline:ppa_start}
  \State \(z_{k+1}\gets\)
  \Call{PPAFallback}{\(z_k,r_k,\rho_{\rm P},\tau_{\max},
  \{\varepsilon^t\}_{t\ge0}\)}
  \quad (Algorithm~\ref{alg:ppa-fallback}). \label{algline:ppa_end}
 \EndIf
\EndFor
\end{algorithmic}
\endgroup
\end{algorithm}

\subsection{Convergence analysis}
\label{sec:global-convergence}
\label{sec:eventual-quadratic-convergence}

We analyze Algorithm~\ref{alg:corrected-ssn-ppa} with stopping tolerance
\(\varepsilon_{\rm stop}=0\) and write \(\rho:=\max\{\rho_{\rm N},\rho_{\rm P}\}<1\).

\begin{theorem}[Global residual convergence]\label{thm:global-corrected-method}
Suppose Assumption~\ref{ass:baseline} holds and \(\ZC\ne\varnothing\).
Unless the algorithm terminates at  a point in \(\ZC\),
\begin{equation}\label{eq:global-residual-contraction}
 r_{k+1}\le\rho r_k,\qquad
 r_k\le\rho^k r_0\longrightarrow0.
\end{equation}
If, in addition, \(\argmin\Phi\) is nonempty and compact, then the outer
sequence is bounded,
\begin{equation}\label{eq:global-distance-convergence}
 \dist(z_k,\ZC)\longrightarrow0,
\end{equation}
and every cluster point belongs to \(\ZC\).
\end{theorem}

\begin{proof}
The initial point is feasible, and both the projected Newton step and the proximal fallback preserve feasibility.
Proposition~\ref{prop:ppa-fallback-finite-exit}  ensures that each call to the fallback terminates after finitely many steps. Accepted Newton and proximal updates satisfy
\(r_{k+1}\le\rho_{\rm N}r_k\) and \(r_{k+1}\le\rho_{\rm P}r_k\),
respectively, which proves \eqref{eq:global-residual-contraction}.

If \(\argmin\Phi\) is nonempty and compact,
Theorem~\ref{thm:small-residual-boundedness} bounds the tail, and hence
the whole sequence. 
Since \(\ResidualC\) is continuous and \(r_k\to0\), every cluster point belongs to \(\ZC\).
A subsequence staying a positive distance from \(\ZC\) would then have
a cluster point in \(\ZC\), a contradiction.
This proves \eqref{eq:global-distance-convergence}.
\qedhere
\end{proof}

Under the additional uniform-curvature and local Hessian Lipschitz assumptions
(Assumptions~\ref{ass:uniform-solution-curvature} and
\ref{ass:local-lipschitz-hessians}), we prove that the adaptive
correction scale \(\kappa_{{\rm c},k}\) makes the proximal fallback inactive after finitely many calls.
Moreover, the iterates converge quadratically to a single solution.

\begin{theorem}[Eventual quadratic convergence]
\label{thm:global-local-tail}
Suppose Assumption~\ref{ass:baseline} holds. Fix 
\(z^*=(x^*,\lambda^*)\in\ZC\) for which
Assumptions~\ref{ass:uniform-solution-curvature} and
\ref{ass:local-lipschitz-hessians} hold.
Unless the algorithm terminates at  a point in \(\ZC\),
the proximal fallback is invoked
only finitely many times,
\(\kappa_{{\rm c},k}\) becomes constant, and
all sufficiently late iterations take face-corrected
semismooth Newton steps.
Moreover, \(z_k\) converges to a solution
\(z^\infty\in\ZC\), and for some \(C_1,C_2>0\)
and all sufficiently large \(k\),
\begin{equation}\label{eq:global-local-quadratic-tail}
 r_{k+1}\le C_1r_k^2,\qquad
 \norm{z_{k+1}-z^\infty}\le C_2\norm{z_k-z^\infty}^2.
\end{equation}
\end{theorem}

\begin{proof}
We consider a nonterminating run.
The uniform-curvature assumption and
Theorem~\ref{thm:ambient-error-bounds} make \(x^*\) the unique primal minimizer,
so Theorem~\ref{thm:global-corrected-method} gives
\(\dist(z_k,\ZC)\to0\).

For the \(k\)th call to \textproc{FCNewtonTrial}, denote its internal
correction data by \((\bar q_k,\bar\lambda_k,\bar P_k,\bar\gamma_k)\) and set
\(\bar{\mathcal F}_k:=\mathcal F_{\min}(\bar q_k)\).
Write \(\bar z_k:=(x_k,\bar\lambda_k)\) and
\(\bar J_k:=J(\bar z_k;\bar P_k)\).

\smallskip\noindent\textit{Step 1. Fallback stops.}\quad
Suppose that the proximal fallback is invoked infinitely often, and index the
corresponding outer iterations by \(k_h\), \(h=0,1,\ldots\). Before the
\(h\)th fallback call,
\[
 \kappa_{{\rm c},k_h}=\kappa_{{\rm c},0}\theta_{\rm c}^{h},
 \qquad
 r_{k_h}\le r_0\rho_{\rm P}^{h}.
\]
Hence \(\kappa_{{\rm c},k_h}\to\infty\), whereas
\(\kappa_{{\rm c},k_h}r_{k_h}\to0\) by
\(1<\theta_{\rm c}<\rho_{\rm P}^{-1}\).
Fix a sufficiently late fallback call. In the next paragraph, we omit its
iteration index and use \(x,p,e,a,r,\kappa_{\rm c}\) for this call.

All visited faces are contained in \(\mathcal F^*\): the initial exposed
face satisfies \(\mathcal F(a)\subseteq\mathcal F^*\), and each move stays
in that face (Lemma~\ref{lem:local-face-separation}\emph{(a)} and
Proposition~\ref{prop:rrc-residual-budget}). For this late call,
\[
 L_B\kappa_{\rm EB}r<\kappa_{\rm c}r<\beta,
\]
where \(\beta\) is the uniform lower bound in
Lemma~\ref{lem:local-face-separation}\emph{(b)}.
The correction therefore continues on a positive-dimensional face with
\(\gamma_{x^*}(\mathcal F)=0\), and stops on a positive-dimensional face with
\(\gamma_{x^*}(\mathcal F)>0\) or at a vertex.
Every reduction actually taken uses a unit minimizer \(d\) satisfying
\(\norm{\nabla\ell(x)d}\le L_B\kappa_{\rm EB}r\), by the same lemma.
This bound is independent of the increasing correction scale.
There are at most \(d_C\) reductions, each of length at most \(D_C\).

Restoring the iteration indices and summing the stationarity changes gives
\begin{equation}\label{eq:adaptive-true-face-budget}
 \norm{\nabla\ell(x_{k_h})(\bar q_{k_h}-p_{k_h})}
 \le d_C D_C L_B\kappa_{\rm EB}r_{k_h}.
\end{equation}
Theorem~\ref{thm:rrc-rank-recovery}\emph{(a)--(b)}, applied with the
fixed coefficient \(c=d_C D_C L_B\kappa_{\rm EB}\), gives a nearby optimal
dual variable on each returned face. It also gives
\(\norm{\bar J_{k_h}^{-1}}\le M_J\), with \(M_J\) independent of \(h\).
The preceding face bound gives \(\bar\gamma_{k_h}\ge\beta\).
Since \(\chi(r_{k_h})\to0\), the inequality
\(\bar\gamma_{k_h}>\chi(r_{k_h})\) eventually holds.
The correction data satisfy \eqref{eq:trial-output-conditions} with the fixed
coefficient \(c=d_C D_C L_B\kappa_{\rm EB}\).
Proposition~\ref{prop:corrected-newton-trial}, with
\(\gamma_{\rm tol}=\chi(r_{k_h})<\bar\gamma_{k_h}\), therefore ensures that
\textproc{FCNewtonTrial} succeeds and gives
\(\norm{\ResidualC(z_{k_h}^{\rm P})}\le Mr_{k_h}^2\), with \(M\) independent
of \(h\). For all large \(h\), \(Mr_{k_h}\le\rho_{\rm N}\), so the projected
trial is accepted, contradicting a fallback at \(k_h\).

\smallskip\noindent\textit{Step 2. Quadratic estimates.}\quad
Once fallback calls cease, \(\kappa_{{\rm c},k}\equiv\bar\kappa<\infty\)
and \(z_{k+1}=z_k^{\rm P}\) at every later iteration.
In particular, \(\bar\gamma_k>\chi(r_k)\).
For all large \(k\), Lemma~\ref{lem:local-face-separation}\emph{(a)}
and Proposition~\ref{prop:rrc-residual-budget} give
\(\bar{\mathcal F}_k\subseteq\mathcal F^*\).
If a positive-dimensional returned face had
\(\gamma_{x^*}(\bar{\mathcal F}_k)=0\),
Lemma~\ref{lem:local-face-separation}\emph{(b)} would give
\(\bar\gamma_k\le L_B\kappa_{\rm EB}r_k<\chi(r_k)\) for all large \(k\),
because \(r/\chi(r)\to0\), a contradiction.

With the fixed coefficient \(c=d_CD_C\bar\kappa\),
Proposition~\ref{prop:rrc-residual-budget} and
Theorem~\ref{thm:rrc-rank-recovery}\emph{(a)--(b)} therefore give
\(z_k^\sharp=(x^*,\lambda_k^\sharp)\), where
\(\bar{\mathcal F}_k\cap\Lambda^*=\{\lambda_k^\sharp\}\), and
\(\norm{\bar z_k-z_k^\sharp}\le C_{\rm loc}r_k\).
Proposition~\ref{prop:corrected-newton-trial}, with this \(c\) and
\(\gamma_{\rm tol}=\chi(r_k)<\bar\gamma_k\), gives
\[
 r_{k+1}\le Mr_k^2,\qquad
 \norm{z_{k+1}-z_k^\sharp}\le Mr_k^2.
\]
Local Lipschitz continuity near compact \(\ZC\) gives
\(r_k\le L\dist(z_k,\ZC)\), hence
\(\dist(z_{k+1},\ZC)\le ML^2\dist(z_k,\ZC)^2\).

\smallskip\noindent\textit{Step 3. The reference solution stops changing.}\quad
By Step~2, the points \(z_k^\sharp\) belong to a finite set \(\mathcal S\):
there are finitely many faces, and each returned face contains a unique
optimal dual variable. For \(\widehat z=(x^*,\widehat\lambda)\in\mathcal S\),
\(\nabla\ell(x^*)\) is injective on
\(\parsp\mathcal F_{\min}(\widehat\lambda)\), since this minimal face
is contained in the corresponding returned face.

The nearer-endpoint rule prevents a large move near these solutions.
Otherwise, a limiting feasible segment in the minimal face would give a
nonzero direction mapped to zero by \(\nabla\ell(x^*)\), contradicting
injectivity. Appendix~\ref{app:face-localization-regularity-proofs}
proves the following statement.

\begin{claim}\label{claim:fixed-scale-correction}
Fix the correction scale \(\bar\kappa>0\).
For any \(\widehat z\in\mathcal S\), let \(z^j\in\Omega_C\) satisfy
\(z^j\to\widehat z\) and \(r(z^j)>0\).
The corrected points returned by Algorithm~\ref{alg:rrc-face-reduce}
with this scale satisfy \(\bar z^j\to\widehat z\).
\end{claim}

By Step~2, \(\norm{z_{k+1}-z_k^\sharp}\to0\).
On each subsequence where \(z_k^\sharp\) is fixed, the claim gives
\(\norm{\bar z_{k+1}-z_k^\sharp}\to0\).
There are finitely many reference points, so this holds for the whole tail.
The distance bound from Step~2 then gives
\(\norm{z_{k+1}^\sharp-z_k^\sharp}
\le C_{\rm loc}r_{k+1}+\norm{\bar z_{k+1}-z_k^\sharp}\to0\).
Distinct points of \(\mathcal S\) have a positive distance between them.
Thus \(z_k^\sharp=z^\infty\) for all sufficiently large \(k\).
Step~2 gives \(z_k\to z^\infty\), \(r_{k+1}\le Mr_k^2\), and
\(\norm{z_{k+1}-z^\infty}\le Mr_k^2\le ML^2\norm{z_k-z^\infty}^2\).
This proves \eqref{eq:global-local-quadratic-tail} with
\(C_1=M\) and \(C_2=ML^2\).
\qedhere
\end{proof}

{
The following corollary gives a condition under which the Newton steps in
Theorem~\ref{thm:global-local-tail} eventually require no face reduction.

\begin{corollary}[Eventual identification of the projection face]
\label{cor:eventual-projection-face}
Let \(z^\infty=(x^*,\lambda^\infty)\) be the limit in Theorem~\ref{thm:global-local-tail}.
Suppose a nonempty face \(\mathcal F\) of \(C\) satisfies
\[
 \lambda^\infty+\ell(x^*)\in\operatorname{int}\bigl(\mathcal F+N_C(\mathcal F)\bigr)
 \qquad\text{and}\qquad \gamma_{x^*}(\mathcal F)>0,
\]
where \(N_C(\mathcal F)\) is the normal cone at any point in \(\ri\mathcal F\).
Then all sufficiently late Newton steps use the fixed projector \(\Pi_{\parsp\mathcal F}\) without face reduction.
\end{corollary}

\begin{proof}
By Theorem~\ref{thm:global-local-tail}, \(z_k\to z^\infty\). Continuity of \(\ell\) gives
\(\lambda_k+\ell(x_k)\to\lambda^\infty+\ell(x^*)\).
By the interior assumption, \(\lambda_k+\ell(x_k)\) therefore lies in
\(\operatorname{int}(\mathcal F+N_C(\mathcal F))\) for all sufficiently large \(k\),
so its projection onto \(C\) lies in \(\ri\mathcal F\). Hence \(\mathcal F\) is the initial face.
If \(\mathcal F\) is a vertex, \textsc{FaceReduce} returns immediately.
Otherwise, continuity of the smallest singular value on the fixed space \(\parsp\mathcal F\) gives
\(\gamma_{x_k}(\mathcal F)\to\gamma_{x^*}(\mathcal F)>0\).
Since \(\kappa_{{\rm c},k}\) is eventually constant and \(r_k\to0\), we have
\(\gamma_{x_k}(\mathcal F)>\kappa_{{\rm c},k}r_k\) for all sufficiently large \(k\).
In either case, \textsc{FaceReduce} returns \(\Pi_{\parsp\mathcal F}\) on its first pass,
and Theorem~\ref{thm:global-local-tail} guarantees acceptance of the resulting Newton trial.
\qedhere
\end{proof}
}

\section{Spectral-Risk Specialization}
\label{sec:spectral-realization}

We now specialize the preceding framework to spectral-risk models, for which the dual feasible set is a permutahedron generated by the spectral weights. In this section, we write \(\bw\) for the primal variable and \(n\) for the number of losses.

\subsection{Projection and minimal-face geometry}
\label{sec:spectral-projection-geometry}

For smooth convex losses \(\ell_i(\bw)\), let
\(\ell_{(1)}(\bw)\ge\cdots\ge\ell_{(n)}(\bw)\) denote their decreasing
rearrangement. The spectral-risk model is
\begin{equation}\label{eq:spectral-risk-model}
 \min_{\bw\in\R^d}\{g(\bw)+R_\sigma(\bw)\},\qquad
 R_\sigma(\bw)
 =\sum_{i=1}^n\sigma_i\ell_{(i)}(\bw)
 =\max_{q\in\permsig}q^\top\ell(\bw),
\end{equation}
where \(\permsig:=\conv\{Q\bsig:Q\text{ is a permutation matrix}\}\) is the permutahedron and $\bsig$ satisfies \(\sigma_1\ge\cdots\ge\sigma_n\ge0\) and
\(\sum_{i=1}^n\sigma_i=1\). 
Write \([n]:=\{1,\ldots,n\}\), set \(\Sigma_0:=0\), and let
\(\Sigma_k:=\sum_{i=1}^k\sigma_i\) for \(k=1,\ldots,n\).
Equivalently, the permutahedron can be described by the following subset-sum constraints
\citep{Rado1952Inequality,marshall2011inequalities}:
\begin{equation}\label{eq:spectral-permutahedron}
 \permsig=\left\{q\in\R^n:\ \mathbf1_S^\top q\le\Sigma_{|S|}\ (\varnothing\ne S\subsetneq[n]),\ \mathbf1^\top q=\Sigma_n\right\},
\end{equation}
where \(\mathbf1_S\in\R^n\) is the indicator vector.

After sorting, the largest subset sum of each size is a prefix sum, so only the prefix constraints need to be checked.
Therefore, for \(u\in\R^n\), let $Q_u$ be a permutation matrix such that components of \(\widetilde u:=Q_u u\) are decreasing. 
We can compute the projection by \(\projsig(u)=Q_u^\top\widetilde q\) 
where $\widetilde{q}$ is the solution to the following problem:
\[
 \begin{aligned}
 \min_{v\in\R^n}\quad&
   \frac12\norm{v-\widetilde u}^2\\
 \text{s.t.}\quad&
    v_1\ge\cdots\ge v_n,\qquad
    \sum_{i=1}^k v_i\le\Sigma_k\quad(k=1,\ldots,n-1),\qquad
    \sum_{i=1}^n v_i=\Sigma_n.
 \end{aligned}
\]
The isotonic-regression reduction of \citet[Section~3]{lim2016efficient} gives a fast projection algorithm: apply the pool-adjacent-violators algorithm (PAVA) to \(\widetilde u-\bsig\) under a nonincreasing order constraint, then subtract the fitted vector from \(\widetilde u\).
PAVA takes \(O(n)\) time after sorting, so the full projection costs \(O(n\log n)\).

For \(q\in\permsig\), choose a permutation matrix \(Q\) such that
\(\widetilde q:=Qq\) is nonincreasing.
Let
\(i_1<\cdots<i_b\) be its possibly empty list of active prefix indices in
\(\{1,\ldots,n-1\}\), namely,
\[
 \sum_{r=1}^{i_j}\widetilde q_r=\Sigma_{i_j},
 \qquad j=1,\ldots,b.
\]
These indices split the sorted coordinates into consecutive blocks. Set
\(i_0:=0\) and \(i_{b+1}:=n\), and define
\(\mathcal I_j:=\{i_{j-1}+1,\ldots,i_j\}\) for
\(j=1,\ldots,b+1\).
Let \(\widetilde V(\widetilde q)\) have deterministically chosen orthonormal
columns spanning
\[
 \left\{d\in\R^n:
 \mathbf1_{\mathcal I_j}^{\top}d=0,
 \quad j=1,\ldots,b+1\right\},
 \qquad
 V(q):=Q^\top\widetilde V(\widetilde q).
\]
An explicit basis and the proof of the following proposition are given in
Appendix~\ref{app:spectral-details}.

\begin{proposition}
\label{prop:spectral-canonical-selector}
For every \(q\in\permsig\), we have
\[
 \parsp\mathcal F_{\min}(q)
 =Q^\top
 \left\{d\in\R^n:
 \mathbf1_{\mathcal I_j}^{\top}d=0,
 \quad j=1,\ldots,b+1\right\}
 =\operatorname{range}V(q).
\]
Consequently, the orthogonal projector onto
\(\parsp\mathcal F_{\min}(q)\) is given by
\begin{equation}\label{eq:spectral-canonical-selector}
 V(q)V(q)^\top=
 Q^\top\operatorname{blkdiag}_{j=1}^{b+1}
 \left(I_{|\mathcal I_j|}
 -\frac{1}{|\mathcal I_j|}\mathbf1\mathbf1^\top\right)Q.
\end{equation}
For every \(u\) satisfying
\(\projsig(u)=q\), the projector in
\eqref{eq:spectral-canonical-selector} belongs to the Han--Sun family
\(\mathcal P_{\permsig}^{\rm HS}(u)\), defined in
\eqref{eq:hs-jacobian} with \(C=\permsig\).
\end{proposition}
Multiplication by the projector in \eqref{eq:spectral-canonical-selector}
only requires subtracting the mean within each block, without forming a dense
\(n\times n\) matrix.

\subsection{Face correction}
\label{sec:spectral-face-correction}

Fix \(z=(\bw,\lambda)\), and use the current \(q\) and fixed \(e\) from
Algorithm~\ref{alg:rrc-face-reduce}. Set
\(\mathcal F:=\mathcal F_{\min}(q)\). With \(V(q)\) from
Section~\ref{sec:spectral-projection-geometry},
we have that
\(\gamma_{\bw}(\mathcal F)=\min_{\norm v=1}\norm{{\nabla \ell(\bw)} V(q)v}\)
when \(\dim\mathcal F>0\). A unit minimizer \(v_{\min}\) gives
\(d=V(q)v_{\min}\). 
Algorithm~\ref{alg:rrc-face-reduce} needs the largest feasible steps
\(\alpha_\pm:=\max\{\alpha\ge0:q\pm\alpha d\in\mathcal F\}\) along \(d\) and \(-d\).
The following test checks whether a trial step stays in \(\mathcal F\).
Its proof is in Appendix~\ref{app:spectral-details}.

\begin{proposition}[Face feasibility by blockwise sorting]
\label{prop:spectral-blockwise-boundary}
Let \(q\in\permsig\), and use \(Q,i_j,\mathcal I_j\) from
Section~\ref{sec:spectral-projection-geometry}. Set
\(\widetilde q:=Qq\) and \(\widetilde{\mathcal F}:=Q\mathcal F_{\min}(q)\).
For \(\widetilde d\in\parsp\widetilde{\mathcal F}\) and \(\alpha\ge0\),
sort each block of \(\widetilde q+\alpha\widetilde d\) as
\(v_{j,(1)}(\alpha)\ge\cdots\ge v_{j,(|\mathcal I_j|)}(\alpha)\). Then
\[
 \widetilde q+\alpha\widetilde d\in\widetilde{\mathcal F}
 \quad\Longleftrightarrow\quad
 \sum_{r=1}^k v_{j,(r)}(\alpha)
 \le\Sigma_{i_{j-1}+k}-\Sigma_{i_{j-1}}
 \quad(\text{all }j,\ 1\le k<|\mathcal I_j|).
\]
One test costs
\(O(n+\sum_j|\mathcal I_j|\log|\mathcal I_j|)=O(n\log(n+1))\)
time and \(O(n)\) storage.
\end{proposition}

For nonzero \(d\in\parsp\mathcal F\), write \(\widetilde d:=Qd\) and
\(\Delta_S(\widetilde q):=\Sigma_{|S|}-\mathbf1_S^\top\widetilde q\). The largest feasible
steps $\alpha_{ \pm}:=\max \{\alpha \geq 0: q \pm \alpha d \in \mathcal{F}\}$ satisfy
\begin{equation}\label{eq:spectral-maximal-face-step}
\alpha_{+}=\min _{\substack{\varnothing \neq S \subseteq[n] \\ \mathbf{1}_S^{\top} \widetilde{d}>0}} \frac{\Delta_S(\widetilde{q})}{\mathbf{1}_S^{\top} \widetilde{d}}, \quad \alpha_{-}=\min _{\substack{\varnothing \neq S \subseteq[n] \\-\mathbf{1}_S^{\top} \widetilde{d}>0}} \frac{\Delta_S(\widetilde{q})}{-\mathbf{1}_S^{\top} \widetilde{d}} .
\end{equation}
Along either ray, the minimum in \eqref{eq:spectral-maximal-face-step} gives the first step
at which a previously slack constraint becomes tight. The endpoint therefore lies on a proper subface of \(\mathcal F\).
 Indeed, 
since \(d\ne0\) and \(\mathcal F\) is compact, the largest feasible step in each direction is finite.
At either endpoint, a previously inactive constraint becomes active, placing the point on a strictly smaller face.

{A direct implementation of Algorithm~\ref{alg:rrc-face-reduce} repeatedly computes a face reduction direction using \(\nabla\ell (\bw)V(q)\in\mathbb R^{d\times s}\), while each boundary move may reduce \(s\) by only one.
When $s>d$, null-space directions exist, requiring at least
$s-d$ boundary moves, which can be costly when $s\gg d$.
In this case, we can process the null directions of $\nabla \ell(\bw)V(q)$ in batches.
For each batch, we fix most coordinates of $q$ and allow only a small subset to change. 
It is not hard to prove that the remaining free coordinates form a smaller permutahedron.
In each batch, we restrict the number of free coordinates of \(q\) to \(\tilde{s}\), so that only an \(\tilde{s}\)-column submatrix of \(\nabla\ell(\mathbf{w})V(q)\) needs to be computed.
Proposition~\ref{prop:spectral-blockwise-boundary} and \eqref{eq:spectral-maximal-face-step} can then be applied in the selected smaller permutahedron.
These batches eliminate exact null directions of $\nabla \ell (\bw)V(q)$. Algorithm~\ref{alg:rrc-face-reduce} then handles the remaining near-null directions.}

\subsection{Newton system and regularity}

At the corrected point \(\bar z=(\bw,\bar\lambda)\), write
\(H:=H(\bw,\bar\lambda)\), \(B:=\nabla\ell(\bw)\in\R^{d\times n}\), and
\((r_1,e):=\ResidualC(\bar z)\).
Assume \(H\in\R^{d\times d}\) is positive definite.
Let \(V\in\R^{n\times s}\) have orthonormal columns spanning
\(\parsp\bar{\mathcal F}\), where
\(\bar{\mathcal F}:=\mathcal F_{\min}(\bar q)\) and
\(s:=\dim\bar{\mathcal F}\). Set \(\bar P=VV^\top\) and \(B_F:=BV\).
{By \eqref{eq:general-newton-matrix}, the Newton system at \(\bar z\) has the block equations
\begin{align}
 H\Delta\bw+B\Delta\lambda &= -r_1,\notag\\
 -\bar P B^\top\Delta\bw+(I-\bar P)\Delta\lambda &= -e. \label{eq:spectral-dual-newton-block}
\end{align}
Since \(\bar P^2=\bar P\), multiplying \eqref{eq:spectral-dual-newton-block} on the left by \(I-\bar P\) gives \((I-\bar P)(\Delta\lambda+e)=0\).
Thus \(\Delta\lambda+e\in\operatorname{range}(V)\), so \(\Delta\lambda=-e+V\xi\) for some \(\xi\in\R^s\).
Multiplying \eqref{eq:spectral-dual-newton-block} on the left by \(V^\top\) gives \(B_F^\top\Delta\bw=V^\top e\).}
Eliminating \(\Delta {\bw}\) leaves the \(s\times s\) system
\[
 B_F^\top H^{-1}B_F\xi
 =B_F^\top H^{-1}(-r_1+Be)-V^\top e.
\]
We evaluate products with \(H^{-1}\) using a Cholesky factorization of \(H\). After solving for \(\xi\), recover
\(\Delta {\bw}=H^{-1}(-r_1+Be-B_F\xi)\) and \(\Delta\lambda=-e+V\xi\).

For a returned face, \(B_F\) has full column rank, so
\(s\le\min\{d,n-1\}\). After factoring \(H\) and forming the reduced
system, the remaining solve has size \(s\times s\).
At a vertex, \(s=0\), and the update is
\(\Delta {\bw}=H^{-1}(-r_1+Be)\), \(\Delta\lambda=-e\).

At a Newton evaluation point
\((\bw,\lambda)\),
\[
 H=\nabla^2g(\bw)+\sum_{i=1}^n\lambda_i\nabla^2\ell_i(\bw),
 \qquad B=\nabla\ell(\bw).
\]
For example, if \(\ell_i(\bw)=\tfrac12(a_i^\top\bw-b_i)^2\) and
\(g(\bw)=\tfrac\mu2\norm{\bw}^2\), with \(\mu>0\), then
\(H=\mu I+\sum_i\lambda_i a_i a_i^\top\succeq\mu I\) for every
\(\lambda\in\permsig\). Thus Assumption~\ref{ass:uniform-solution-curvature}
holds at  every zero of \(\ResidualC\), and the constant Hessians also satisfy
Assumption~\ref{ass:local-lipschitz-hessians}.
At corrected points, which may lie outside \(\Omega_C\), positive definiteness follows locally from Theorem~\ref{thm:rrc-rank-recovery}\emph{(a)} and \eqref{eq:uniform-tube-bounds}.

When \(H\succ0\) and \(s>0\),
Lemma~\ref{lem:rrc-representative-core-saddle} shows that the selected Jacobian matrix
is nonsingular exactly when \(B_F\) has full column rank, or equivalently,
\(B_F^\top H^{-1}B_F\succ0\).
Here \(\gamma_{\bw}(\bar{\mathcal F})=\sigma_{\min}(B_F)\).
Thus the rank test in face correction and nonsingularity of the reduced
Newton system are determined by the same matrix.

\section{Numerical Experiments}\label{sec:numerical-experiments}
\raggedbottom

We compare high-accuracy performance on three groups:
16 synthetic and portfolio spectral-risk problems, Chebyshev approximation
with nonunique dual solutions, and spectral-risk classification and regression
on five public datasets.

\subsection{Test problems and protocol}
\label{sec:num-protocol}

All problems have the spectral-risk form \eqref{eq:spectral-risk-model}.  We
use CVaR95, CVaR99 and a three-level spectrum (ThreeStep) in the first group.
CVaR95 and CVaR99 average, respectively, the largest
\(5\%\) and \(1\%\) of the losses.  The ThreeStep spectrum assigns relative
weights \(10\), \(3\), and \(1\) to the largest \(1\%\), the next \(9\%\),
and the remaining losses, and then normalizes the weights to sum to one.

{
We measure accuracy by the normalized natural residual
\[
 \eta_R(w,\lambda)=
 \frac{\norm{\ResidualC(w,\lambda)}}
 {1+\norm{\nabla g(w)}+\norm{\nabla\ell(w)\lambda}+\norm{\lambda}}.
\]
All methods use the same initial point and a 600-second limit. The first
two groups use one computational thread. For the public-data group,
\(w_0=0\) and \(\lambda_0=\mathbf1/n\). A problem is solved when \(\eta_R\le10^{-12}\).
Each method is run three times on each problem; reported times and terminal
residuals are medians.
}

We compare three methods.
{\textbf{FC-SSN-PPA} uses the corrected Newton trial and proximal fallback
of Algorithm~\ref{alg:corrected-ssn-ppa}.
For Chebyshev, every outer iteration calls face correction.
For other experiments, it first uses PPA and activates
face correction once \(\eta_R<10^{-3}\) or $10^{-4}$.}

{\textbf{Classical SSN}    
computes \(d\) by solving \((J+\mu I)d=-\ResidualC(x,\lambda)\), where \(J\in\partial\ResidualC(x,\lambda)\) and \(\mu\geq0\), and then takes a full step.
It has no face correction, residual acceptance test, or proximal safeguard.}

\textbf{PPA} is the standard proximal point method described in Section~\ref{subsec:proximal-fallback}.

For the first two groups, curves show \(\eta_R\) after each outer update, using the
repetition whose total time is closest to the three-run median.
If an inner solve reaches the time limit, the last outer residual is
held to that limit.

\subsection{Results on the 16 spectral-risk problems}
\label{sec:num-high-accuracy}

The test set contains four synthetic instances and twelve
portfolio instances.

The synthetic problems use squared losses and quadratic regularization:
\[
 \ell_i(w)=\tfrac12(a_i^\top w-b_i)^2, i=1,\dots ,n,
 \qquad g(w)=\tfrac{10^{-3}}2\norm{w}^2.
\]
We use two synthetic datasets denoted by S1 and S2, with $(n,d)=(2000,50)$ and $(n,d)=(5000,100)$ respectively. 
The features form five normalized Gaussian clusters and include \(20\%\) duplicated observations; the responses contain a two-component Gaussian noise mixture. 
For each synthetic dataset, we use CVaR99 and ThreeStep.

For real datasets, we use long--short portfolio problems.
Let \(R_t\in\mathbb R^{n_a}\) be the vector of asset returns on day \(t\) and
\(\bar R=T^{-1}\sum_{t=1}^T R_t\). We solve
\[
 \min_{\mathbf{1}^{\top} w=1}
 \frac{10^{-4}}2\norm{w}^2-\bar R^\top w
 +\sum_{t=1}^T\sigma_t\ell_{(t)}(w),
\]
where \(\ell_t(w)=-R_t^\top w\) is the portfolio loss on day \(t\).
We eliminate the  budget constraint \(\mathbf{1}^\top w=1\) by  writing $w=w_0+Uy$, where $w_0=\frac{1}{n_a}\mathbf{1}, y\in\mathbb{R}^{n_a-1}$ and $U\in\mathbb{R}^{n_a\times(n_a-1)}, \mathbf{1}^\top U=0, U^\top U=I$.
We use the 49 Industry Portfolios (FF49) and the 100 Portfolios
Formed on Size and Book-to-Market (FF100), with the CVaR95 and CVaR99 spectra.
For each dataset, the sample windows contain the last
\(T\in\{1000,2500,5000\}\) complete daily observations through December 31,
2024.\footnote{The frozen December 2024 return archive is available at
\url{https://mba.tuck.dartmouth.edu/pages/faculty/ken.french/data_library_202412_archive.html}.}

\begin{table}[H]
\centering
\caption{Three-run median results on the 16 spectral-risk instances.
Solved counts require success in all repetitions. Median time uses solved
instances; a dash indicates no successful runs. Mean penalized time averages all instance medians, assigning
600 seconds to unsuccessful repetitions. Terminal residuals include all instances.
\label{tab:aligned-sixteen-summary}}
{\scriptsize
\begin{tabular*}{\linewidth}{@{\extracolsep{\fill}}lrrrrr@{}}
\toprule
Method
& \multicolumn{1}{c}{Solved at \(10^{-9}\)}
& \multicolumn{1}{c}{Solved at \(10^{-12}\)}
& \multicolumn{1}{c}{Median time (s)}
& \multicolumn{1}{c}{Mean penalized time (s)}
& \multicolumn{1}{c}{Median terminal \(\eta_R\)}\\
\midrule
FC-SSN-PPA       & \textbf{16/16} & \textbf{16/16} & \textbf{26.38} & \textbf{39.18} & \(\mathbf{5.73\mathrm{e}{-17}}\)\\
Classical SSN    & 13/16          &  9/16          & 284.96          & 411.43         & \(1.00\mathrm{e}{-12}\)\\
PPA              & 11/16          &  0/16          & --              & 600.00         & \(3.44\mathrm{e}{-10}\)\\
\bottomrule
\end{tabular*}}
\end{table}

\begin{figure}[!t]
\centering
\includegraphics[width=0.98\textwidth]{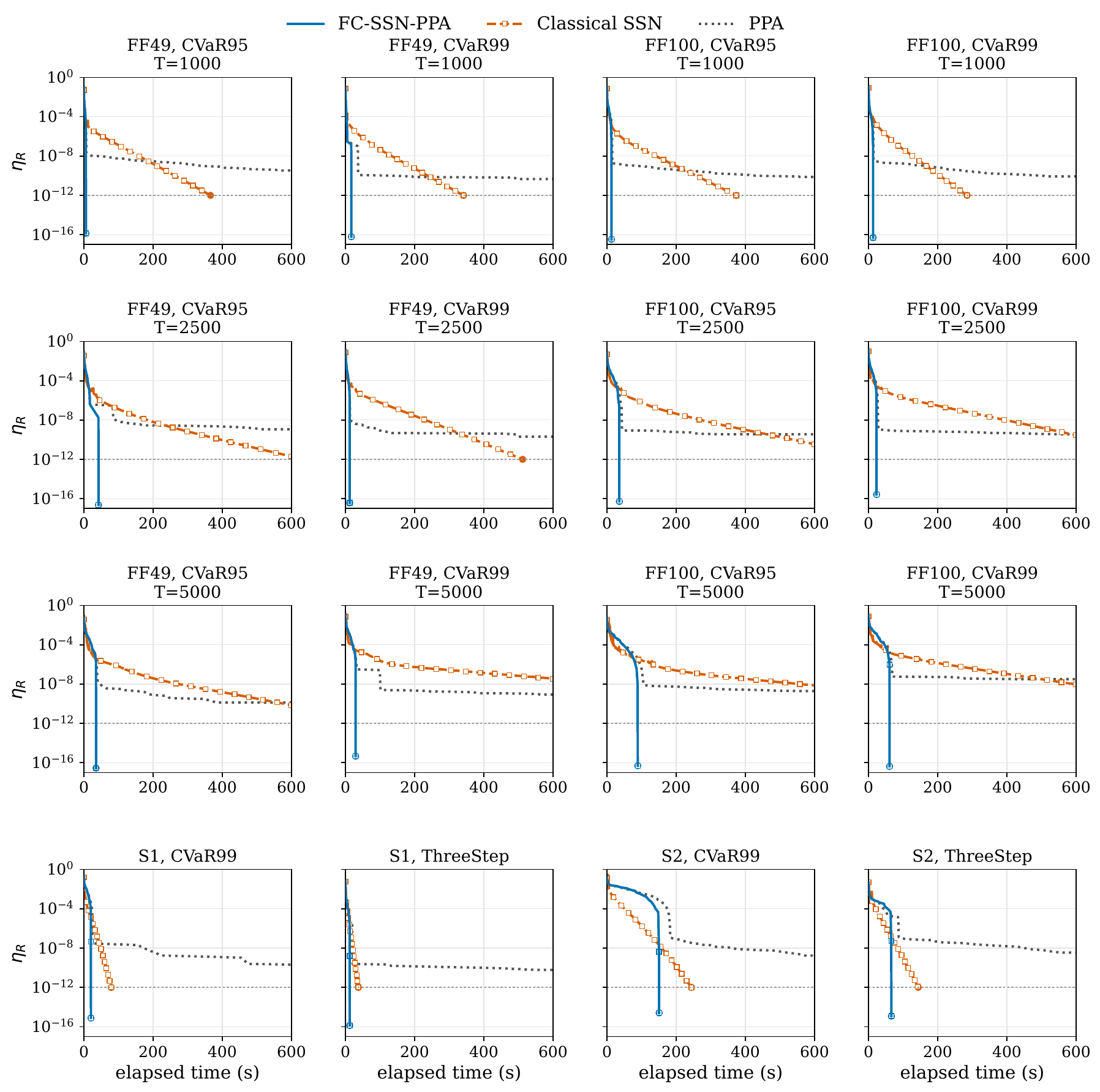}
\caption{Normalized residual histories for the sixteen spectral-risk instances over 600
seconds.  The dotted line marks \(10^{-12}\); squares mark SSN updates and
circles mark first target hits.  FC-SSN-PPA activates face
correction at \(\eta_R<10^{-4}\) and then uses the adaptive correction-scale update.}
\label{fig:aligned-sixteen-residual-time}
\end{figure}

FC-SSN-PPA reaches \(\eta_R\le10^{-12}\) on all 16 problems
(Table~\ref{tab:aligned-sixteen-summary} and
Figure~\ref{fig:aligned-sixteen-residual-time}). Classical SSN reaches
this accuracy on 9 problems, and PPA reaches none within 600 seconds.
At \(10^{-9}\), Classical SSN and PPA solve 13 and 11 problems, respectively.
The main difference is therefore in the high-accuracy phase.

\subsection{Chebyshev approximation with nonunique dual solutions}
\label{sec:chebyshev-minimax}

{
The second experiment makes the source of degeneracy explicit: pairs of losses
remain exactly equal at every iterate, resulting in nonunique dual variables.
We fix \(n=200\) and use symmetric Chebyshev nodes. Set
\(x_j=\cos((2j-1)\pi/(2n))\), \(j=1,\ldots,n/2\), and take
\(s_j=-x_j\), \(s_{n+1-j}=x_j\). For \(d\in\{20,40,80\}\), define
\[
 a_d(s)=\bigl(T_0(s),T_2(s),\ldots,T_{2(d-1)}(s)\bigr)^\top,
 \qquad b_d(s)=\frac{1}{1+(d/2)^2s^2},
\]
where \(T_j\) is the Chebyshev polynomial of degree \(j\). The target scales
with \(d\) to keep the approximation problem nontrivial as the basis is enlarged.
Choose \(\ell_i(w)=\tfrac12(a_d(s_i)^\top w-b_d(s_i))^2\),
\(i=1,\ldots,n\), and solve
\[
 \min_{w\in\mathbb R^d}
 \frac{2\times10^{-8}}2\norm{w}^2+\max_{1\le i\le n}\ell_i(w).
\]
Here \(C=\Delta_{200}\) is the probability simplex. Since both the basis and
the target are even,
\[
 \ell_j(w)=\ell_{n+1-j}(w)
 \qquad (j=1,\ldots,100; w\in\mathbb R^d).
\]
Thus the problem contains 100 pairs of identical losses at every iterate.
An active pair allows its total dual weight to be split in different ways.
If the projected dual point gives positive weight to both members of a pair, transferring weight between them gives a nonzero face direction \(h\) with \(\nabla\ell(w)h=0\). Lemma~\ref{lem:rrc-representative-core-saddle} then gives a singular Jacobian matrix.
The positive ridge keeps the primal objective strongly convex.
FC-SSN-PPA and PPA use identical proximal settings in this comparison.}

\begin{table}[H]
\centering
\caption{High-accuracy results for the symmetric Chebyshev instances.
Entries are three-run medians. A dash indicates that none of
the three runs reaches the target within 600 seconds. Updates count committed outer steps, excluding inner Newton iterations
and PPA substeps.\label{tab:chebyshev-representative}}
{\scriptsize
\begin{tabular*}{\linewidth}{@{\extracolsep{\fill}}c@{\quad}rrr@{\quad}rrr@{\quad}rrr@{}}
\toprule
& \multicolumn{3}{c}{FC-SSN-PPA}
& \multicolumn{3}{c}{Classical SSN}
& \multicolumn{3}{c}{PPA}\\
\cmidrule(lr){2-4}\cmidrule(lr){5-7}\cmidrule(lr){8-10}
\(d\) & updates & \(\eta_R\) & time (s)
& updates & \(\eta_R\) & time (s)
& updates & \(\eta_R\) & time (s)\\
\midrule
20 & 20 & \(4.69\mathrm{e}{-13}\) & \textbf{8.35}
   & \(3{,}700\) & \(9.97\mathrm{e}{-13}\) & 18.39
   & 35 & \(9.54\mathrm{e}{-13}\) & 536.97\\
40 & 17 & \(1.89\mathrm{e}{-13}\) & \textbf{21.79}
   & \(11{,}891\) & \(9.93\mathrm{e}{-13}\) & 54.22
   & 41 & \(2.45\mathrm{e}{-11}\) & --\\
80 & 13 & \(2.77\mathrm{e}{-13}\) & \textbf{12.67}
   & \(5{,}712\) & \(9.99\mathrm{e}{-13}\) & 30.20
   & 40 & \(2.22\mathrm{e}{-11}\) & --\\
\bottomrule
\end{tabular*}}
\end{table}

\begin{figure}[!ht]
\centering
\includegraphics[width=0.98\textwidth]{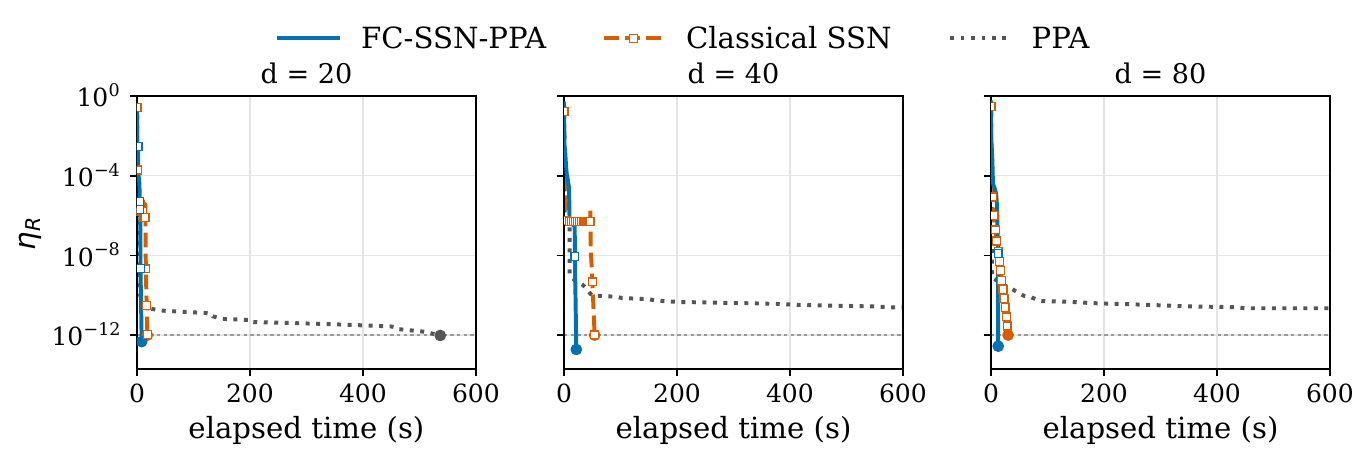}
\caption{Normalized residual histories for the symmetric Chebyshev instances,
with \(n=200\) at every dimension. The dotted
line marks \(10^{-12}\), and all panels use the same 600-second range.
Squares mark  accepted corrected Newton steps for FC-SSN-PPA and sampled full steps
for Classical SSN. FC-SSN-PPA and PPA use the same proximal settings.}
\label{fig:chebyshev-representative-time}
\end{figure}

FC-SSN-PPA reaches the target in all nine runs and has the
smallest median time at all three dimensions under the shared proximal settings
(Table~\ref{tab:chebyshev-representative} and
Figure~\ref{fig:chebyshev-representative-time}). It is about 2.2--2.5 times
faster than Classical SSN. PPA reaches the target at \(d=20\), but remains
above it at \(d=40,80\) after 600 seconds. 
In each case, FC-SSN-PPA reaches the target using corrected Newton steps in the final phase.

% BEGIN FIVE-DATASET EXPERIMENT
\Needspace{10\baselineskip}
\subsection{Spectral-risk learning on public datasets}
\label{sec:num-public-classification}

We next compare FC-SSN-PPA, Classical SSN, and PPA on five public datasets, three for classification and two for regression.
Table~\ref{tab:public-classification} gives the sample size \(n\) and the number
of optimization variables \(d\) for each dataset.
On Emotion, we use the softmax loss with one coefficient per feature in each of six classes, so its 45 features give \(d=6\times45=270\).
On splice and a1a, both binary classification datasets, we use the logistic loss
\(\ell_i(w)=\log(1+\exp(-y_i a_i^\top w))\) with labels \(y_i\in\{-1,1\}\).
For the two regression datasets, Communities and Residential, we use the squared loss
\(\ell_i(w)=\tfrac12(a_i^\top w-y_i)^2\).
In each case, we solve~\eqref{eq:spectral-risk-model} with \(g(w)=10^{-3}\norm{w}^2/2\) and \(C=\permsig\).

Each dataset is paired with CVaR95, the exponential spectral risk measure
with parameter \(2\) (ESRM2), and Extremile with exponent \(2.1\).
For \(v_i=1-i/n\), \(i=0,\ldots,n\), the latter two spectra are
\[
 \sigma_i^{\rm E}=\frac{e^{2v_{i-1}}-e^{2v_i}}{e^2-1},
 \qquad
 \sigma_i^{\rm X}=v_{i-1}^{2.1}-v_i^{2.1},
 \qquad i=1,\ldots,n.
\]

\begingroup
\setlength{\intextsep}{8pt}
\begin{table}[H]
\centering
\caption{Spectral-risk learning on five public datasets. Numerical entries are
median times to target (seconds), with success in all three runs. NR denotes
no successful run; parentheses give the median terminal \(\eta_R\).
Boldface marks the smallest successful median time.
\label{tab:public-classification}}
{\footnotesize
\setlength{\tabcolsep}{3pt}%
\renewcommand{\arraystretch}{1.08}%
\begin{tabular*}{\linewidth}{@{\extracolsep{\fill}}lrrlrrr@{}}
\toprule
Data & \(n\) & \(d\) & Spectrum & FC-SSN-PPA & Classical SSN & PPA\\
\midrule
\multirow{3}{*}{Emotion} & \multirow{3}{*}{4000} & \multirow{3}{*}{270} & CVaR95 & \textbf{90.224} & 109.564 & NR (\(1.15\mathrm{e}{-12}\))\\
 & &  & ESRM2 & \textbf{27.148} & 30.989 & 39.182\\
 & &  & Extremile 2.1 & 36.798 & 40.361 & \textbf{22.841}\\
\midrule
\multirow{3}{*}{splice} & \multirow{3}{*}{1000} & \multirow{3}{*}{60} & CVaR95 & 0.607 & \textbf{0.079} & 0.442\\
 & &  & ESRM2 & \textbf{27.933} & NR (\(7.63\mathrm{e}{-5}\)) & NR (\(4.97\mathrm{e}{-11}\))\\
 & &  & Extremile 2.1 & \textbf{23.858} & NR (\(4.87\mathrm{e}{-5}\)) & 75.109\\
\midrule
\multirow{3}{*}{a1a} & \multirow{3}{*}{1605} & \multirow{3}{*}{123} & CVaR95 & 2.153 & \textbf{1.345} & 1.556\\
 & &  & ESRM2 & \textbf{127.153} & NR (\(7.59\mathrm{e}{-6}\)) & NR (\(1.59\mathrm{e}{-7}\))\\
 & &  & Extremile 2.1 & \textbf{59.255} & 458.358 & NR (\(1.56\mathrm{e}{-7}\))\\
\midrule
\multirow{3}{*}{Communities} & \multirow{3}{*}{1994} & \multirow{3}{*}{100} & CVaR95 & \textbf{55.014} & 76.390 & NR (\(9.17\mathrm{e}{-10}\))\\
 & &  & ESRM2 & \textbf{41.589} & 55.256 & NR (\(1.26\mathrm{e}{-12}\))\\
 & &  & Extremile 2.1 & \textbf{48.460} & NR (\(7.59\mathrm{e}{-6}\)) & NR (\(2.31\mathrm{e}{-12}\))\\
\midrule
\multirow{3}{*}{Residential} & \multirow{3}{*}{372} & \multirow{3}{*}{103} & CVaR95 & 11.066 & \textbf{2.266} & NR (\(6.40\mathrm{e}{-12}\))\\
 & &  & ESRM2 & \textbf{4.208} & 17.047 & NR (\(3.77\mathrm{e}{-11}\))\\
 & &  & Extremile 2.1 & \textbf{3.405} & 10.815 & 30.123\\
\bottomrule
\end{tabular*}}
\end{table}
\endgroup

{
Table~\ref{tab:public-classification} shows that FC-SSN-PPA reaches the
target on all 15 tasks in all three repetitions, compared with 11 tasks
for Classical SSN and six for PPA. It has the smallest median time on
11 tasks; Classical SSN and PPA are fastest on three and one, respectively.
This consistent success covers binary logistic, multiclass softmax, and
squared-loss objectives. FC-SSN-PPA is also the only successful method on
splice--ESRM2, a1a--ESRM2, and Communities--Extremile~2.1.

FC-SSN-PPA has a clearer advantage over the other two methods on ESRM2 and Extremile~2.1 than on CVaR95.
For CVaR95, both FC-SSN-PPA
and Classical SSN solve all five tasks, and Classical SSN is faster on
three. 
For ESRM2 and Extremile~2.1, which are more challenging due to the lack of sparsity,
FC-SSN-PPA solves all ten tasks and is fastest on nine, while Classical SSN
and PPA solve six and four, respectively. 

For example, on a1a--Extremile~2.1, FC-SSN-PPA achieves a \(7.7\times\) speedup over Classical SSN.
On Residential, its speedups over Classical SSN are \(4.1\times\) for ESRM2 and \(3.2\times\) for Extremile~2.1.
On Residential--Extremile~2.1, it also achieves an \(8.8\times\) speedup over PPA.

}

\flushbottom
\Needspace{10\baselineskip}
\section{Conclusion}\label{sec:conclusion}

We developed a dual face correction for the natural residual of smooth
convex--linear minimax problems. The correction moves the projected dual point
to a smaller face while controlling the change in stationarity. Under the
local curvature and smoothness assumptions, the corrected Jacobian matrices have uniformly bounded
inverses, and the corrected trial satisfies a quadratic one-step estimate. The adaptive method uses
a proximal fallback for global residual convergence.
Under the stated local assumptions, the fallback eventually
stops, and the iterates converge Q-quadratically to a single solution.

\begin{appendices}
\makeatletter
\renewcommand{\theHsection}{app.\Alph{section}}
\renewcommand{\theHsubsection}{\theHsection.\arabic{subsection}}
\makeatother

\section[Proofs for Projectors and Jacobian Matrices]{Proofs for Projectors and Jacobian Matrices}
\label{app:hs-reductions}

\begin{proof}[Proof of Proposition~\ref{prop:all-active-newton-derivative}]
Equation~\eqref{eq:all-active-moving-selector} follows from
\citet[Lemma~2.1]{han1997newton}.
Now fix \(z=(x,\lambda)\) and set \(v:=\lambda+\ell(x)\).
By continuity, choose a neighborhood \(\mathcal U(z)\) of \(z\)
such that, for every
\(\widehat z=(\widehat x,\widehat\lambda)\in\mathcal U(z)\),
\(\widehat v:=\widehat\lambda+\ell(\widehat x)\in\mathcal U(v)\).
For arbitrary
\(\widehat P\in\mathcal P_C^{\rm HS}(\widehat v)\), put
\(\widehat J:=J(\widehat z;\widehat P)\),
\(\Delta x:=\widehat x-x\), and
\(\Delta\lambda:=\widehat\lambda-\lambda\). The first residual block is
continuously differentiable, so a Taylor expansion at \(\widehat z\) gives
\[
 \ResidualCone(\widehat z)-\ResidualCone(z)
 =H(\widehat x,\widehat\lambda)\Delta x
  +\nabla\ell(\widehat x)\Delta\lambda
  +o(\norm{\widehat z-z}).
\]
By the first part,
\(
 \projC(\widehat v)-\projC(v)=\widehat P(\widehat v-v)
\). Therefore,
\begin{align*}
 \ResidualCtwo(\widehat z)-\ResidualCtwo(z)
 &=\Delta\lambda
   -\widehat P\bigl(\Delta\lambda+
      \ell(\widehat x)-\ell(x)\bigr)=-\widehat P {\nabla\ell(\widehat x)}^\top\Delta x
   +(I-\widehat P)\Delta\lambda
   +o(\norm{\widehat z-z}),
\end{align*}
where we used a Taylor expansion of \(\ell\) at \(\widehat x\):
\(
 \ell(\widehat x)-\ell(x)
 ={\nabla\ell(\widehat x)}^\top\Delta x+o(\norm{\Delta x})
\).
Combining the two block expansions yields
the desired \eqref{eq:residual-newton-derivative}.
Every matrix in \(\mathcal P_C^{\rm HS}\) is an orthogonal projector, so
\(\norm{\widehat P}\le1\); hence the remainder estimate is uniform over all
admissible choices of \(\widehat P\), proving
\eqref{eq:residual-newton-derivative} for every
\(\widehat J\in\mathcal J_C(\widehat z)\).
\qedhere
\end{proof}

\begin{proof}[Proof of Lemma~\ref{lem:rrc-all-active-hs}]
We first find a KKT multiplier \((\alpha,\beta)\) for which \(R_{\operatorname{supp}(\alpha)}\) has full row rank. Its support is then an admissible index set in \(\mathcal D_C(u)\).
The set \(\mathcal M_C(u)\) is a nonempty polyhedron. To choose an extreme point, we first rule out lines in this set.
If \((\alpha,\beta)+t(d_\alpha,d_\beta)\) belonged to \(\mathcal M_C(u)\) for every \(t\in\R\), nonnegativity of \(\alpha+td_\alpha\) would force \(d_\alpha=0\).
The stationarity equation would then give \(E^\top d_\beta=0\), and full row rank of \(E\) would force \(d_\beta=0\).
Thus \(\mathcal M_C(u)\) contains no line, so it has an extreme point~\citep[Corollary~18.5.3]{Rockafellar1970ConvexAnalysis}.

Choose an extreme point \((\alpha^e,\beta^e)\), and put \(S=\operatorname{supp}(\alpha^e)\).
If \(R_S=[G_S^\top\ E^\top]^\top\) were not full row rank, there would be a nonzero pair \((d_S,d_\beta)\) satisfying
\(G_S^\top d_S+E^\top d_\beta=0\).
Extend \(d_S\) by zero outside \(S\) to obtain \(d\).
Since \(\alpha_i^e>0\) on \(S\), both \((\alpha^e\pm\epsilon d,\beta^e\pm\epsilon d_\beta)\) would belong to \(\mathcal M_C(u)\) for all sufficiently small \(\epsilon>0\), contradicting extremality.
Hence \(R_S\) has full row rank.

Let \(R_{I(u)}=[G_{I(u)}^\top\ E^\top]^\top\).
Extend the rows of \(R_S\) by rows of \(G_{I(u)\setminus S}\) until they
span \(\operatorname{row}R_{I(u)}\); denote the resulting inequality index set by
\(\mathcal J\).  Then \(S\subseteq\mathcal J\subseteq I(u)\),
\(R_{\mathcal J}:=[G_{\mathcal J}^\top\ E^\top]^\top\) has full row rank, and
\(\operatorname{row}R_{\mathcal J}=\operatorname{row}R_{I(u)}\).  Hence
\(\mathcal J\in\mathcal D_C(u)\). Write \(\dagger\) for the Moore--Penrose pseudoinverse. The all-active formula
\(P_{\rm act}(u):=I-R_{I(u)}^\top(R_{I(u)}R_{I(u)}^\top)^\dagger R_{I(u)}\) and the full-row-rank formula indexed by \(\mathcal J\)
both subtract the orthogonal projector onto this common row space. Hence
\(P_{\rm act}(u)\in\mathcal P_C^{\rm HS}(u)\). Finally, the null space of the
complete active-row matrix is precisely the space parallel to the minimal
face, so \(P_{\rm act}(u)=\Pi_{\parsp\mathcal F_{\min}(p)}=P_C(u)\).
This proves the lemma.
\qedhere
\end{proof}
\begin{remark}
\label{rem:rrc-selector-computation}
The projector is determined by the span of the active inequality rows together with the equality rows.
Replacing these rows by a basis, for example one obtained by rank-revealing QR, leaves the tangent space and its projector unchanged.
One may also eliminate the equalities in orthonormal null-space coordinates; mapping the resulting projector back to the original coordinates gives the same \(P_C(u)\).
At a vertex, the tangent space is \(\{0\}\) and \(P_C(u)=0\).
\end{remark}

\Needspace{9\baselineskip}
\subsection[Block factorization and inverse]{Block factorization and inverse}
\label{app:corrected-saddle-inverse}

Use the notation of Lemma~\ref{lem:rrc-representative-core-saddle}.
Write \(J:=J(z;P)\), denote the smaller block in
\eqref{eq:rrc-representative-core} by \(K\), and complete \(V\) to an
orthogonal matrix \([V\ W]\). With
\(Q:=\operatorname{diag}(I,[V\ W])\),
\begin{equation}\label{eq:rrc-representative-factorization}
 Q^\top JQ
 =
 \begin{bmatrix}
 H&A&\nabla\ell(x)W\\
 -A^\top&0&0\\
 0&0&I
 \end{bmatrix},
\end{equation}
which is block upper triangular with diagonal blocks \(K\) and \(I\).
This proves \eqref{eq:rrc-representative-core}.
For \(\dim\mathcal F>0\) and \(H\succ0\), set
\(S_A:=A^\top H^{-1}A\). Block elimination shows that \(K\) is nonsingular
exactly when \(S_A\) is nonsingular, or equivalently when \(A\) has full
column rank. In this case,
\[
 K^{-1}=
 \begin{bmatrix}
 H^{-1}-H^{-1}AS_A^{-1}A^\top H^{-1}&-H^{-1}AS_A^{-1}\\
 S_A^{-1}A^\top H^{-1}&S_A^{-1}
 \end{bmatrix}.
\]
The remaining dual directions enter the primal equations through
\(\nabla\ell(x)W\). Since \(\norm A\le\norm{\nabla\ell(x)}\), bounds on
\(H^{-1}\), \(S_A^{-1}\), and \(\nabla\ell(x)\) bound the full inverse
\(J^{-1}\).

At a corrected point \(z=\bar z=(x,\bar\lambda)\) satisfying
\eqref{eq:uniform-tube-bounds}, take \(V\) spanning
\(\parsp\bar{\mathcal F}\). For \(\dim\bar{\mathcal F}>0\), the condition
\(\gamma_x(\bar{\mathcal F})\ge\beta>0\) gives
\(S_A\succeq(\beta^2/M_H)I\), so the inverse formula yields the uniform
bound in Theorem~\ref{thm:rrc-rank-recovery}\emph{(b)}.
At a vertex, \(V,A\) have no columns, \(P=0\), and \(K=H\).
The matrix \(J\) is then block triangular, and the same bounds on
\(H^{-1}\) and \(\nabla\ell(x)\) give the inverse bound.

\Needspace{6\baselineskip}
\subsection[Example calculation]{Calculation for Example~\ref{ex:rrc-extreme-not-uniform}}
\label{app:example-calculation}

For the data in Example~\ref{ex:rrc-extreme-not-uniform}, write
\(z=(x,\lambda)\) and use the decomposition
\eqref{eq:rrc-projection-decomposition}. For sufficiently small \(x\ne0\),
\[
 p=\left(\tfrac12+\tfrac14x^2,\tfrac12-\tfrac14x^2\right),\qquad
 a=\tfrac14x^2\mathbf1,\qquad
 \mathcal F(a)=\Delta_2,\qquad \nabla\ell(x)=[x,0].
\]
For any \(q\in\Delta_2\),
\(\nabla\ell(x)(q-p)=x(q_1-\tfrac12-\tfrac14x^2)\).
Since \(x\ne0\) and \(q_1+q_2=1\), this quantity vanishes only when
\(q_1=\tfrac12+\tfrac14x^2=p_1\) and \(q_2=1-q_1=p_2\).
Thus, by Proposition~\ref{prop:rrc-residual-preserving-multipliers}, the full residual can be preserved at fixed \(x\) only by leaving the dual variable unchanged.
With the unit tangent basis
\(V=2^{-1/2}(1,-1)^\top\),
\(\nabla\ell(x)V=x/\sqrt2\), and
\[
 \gamma_x(\Delta_2)=\frac{|x|}{\sqrt2},\qquad
 H(x,\lambda)=\frac32,\qquad
 (\nabla\ell(x)V)^\top H(x,\lambda)^{-1}(\nabla\ell(x)V)=\frac{x^2}{3}.
\]
Lemma~\ref{lem:rrc-representative-core-saddle} shows that the selected Jacobian
matrix is nonsingular for every \(x\ne0\). The inverse formula in
Appendix~\ref{app:corrected-saddle-inverse} nevertheless gives
\[
 \norm{J(z;P_C(\lambda+\ell(x)))^{-1}}=\Theta(|x|^{-2}),
 \qquad
 r=\norm{\ResidualC(z)}
 =\sqrt{\frac94x^2+\frac18x^4}
 =\frac32|x|+O(|x|^3).
\]
Moreover, \(\gamma_x(\Delta_2)/r=1/\sqrt{9/2+x^2/4}\to\sqrt2/3\) as \(x\to0\).
Hence any fixed \(\kappa_{\rm c}>\sqrt2/3\) triggers face reduction in
Algorithm~\ref{alg:rrc-face-reduce} for all sufficiently small \(x\ne0\).
The move reaches a vertex, where \(\bar P=0\) and
\(\bar H:=H(x,\bar\lambda)\in\{1-x^2/4,2-x^2/4\}\).
For \(|x|\le1\), \(\bar H\ge3/4\).
The block triangular form of \(J((x,\bar\lambda);0)\) in
\eqref{eq:general-newton-matrix} therefore gives a uniformly bounded inverse.
This holds for either endpoint, while the residual perturbation remains \(O(r)\).

\section{Proofs for Newton Steps and Convergence}
\label{app:face-localization-regularity-proofs}
\begingroup

\begin{proof}[Proof of Claim~\ref{claim:corrected-residual-expansion} in Proposition~\ref{prop:corrected-newton-trial}]
Under Assumption~\ref{ass:local-lipschitz-hessians}, Taylor expansion at
\(\bar z\), using \(\ResidualCone(z^\sharp)=0\) and the distance bound
\eqref{eq:adaptive-one-step-bounds}, gives
\[
 \ResidualCone(\bar z)
 =H(x,\bar\lambda)(x-x^*)+
 \nabla\ell(x)(\bar\lambda-\lambda^\sharp)+O(r^2).
\]

For the second block, \(\bar q\in\mathcal F(a)\cap\ri\bar{\mathcal F}\)
implies \(\bar Pa=0\).
Moreover, \(\bar{\mathcal F}\subseteq\mathcal F^*\) gives
\(\bar P\ell(x^*)=0\), while
\(\bar q,\lambda^\sharp\in\bar{\mathcal F}\).
Since \(\bar q-\lambda^\sharp\in\parsp\bar{\mathcal F}\),
\(\bar\lambda=\bar q+e\), and \(\ResidualCtwo(\bar z)=e\), these relations
and Taylor expansion of \(\ell\) at \(x\) give
\[
 \begin{aligned}
 \ResidualCtwo(\bar z)
 &=(I-\bar P)(\bar\lambda-\lambda^\sharp)
 -\bar P\bigl(\ell(x)-\ell(x^*)\bigr)\\
 &=-\bar P\nabla\ell(x)^\top(x-x^*)+
 (I-\bar P)(\bar\lambda-\lambda^\sharp)+O(r^2).
 \end{aligned}
\]
The remainder constants are uniform because \(\Lambda^*\) is compact,
\(\norm{\bar P}\le1\), and the Taylor segments remain in \(\mathcal U_x\).

Combining the two blocks proves \eqref{eq:adaptive-newton-expansion}.
With \(c\) fixed, the remainder bound is uniform over the
admissible correction outputs, even when \(\kappa_{\rm c}\) varies.
\qedhere
\end{proof}

\begin{proof}[Proof of Claim~\ref{claim:fixed-scale-correction} in Theorem~\ref{thm:global-local-tail}]
Fix \(\widehat z=(x^*,\widehat\lambda)\in\mathcal S\).
By the construction of \(\mathcal S\), \(\nabla\ell(x^*)\) is injective
on \(\parsp\mathcal F_{\min}(\widehat\lambda)\).
For the inputs \(z^j=(x^j,\lambda^j)\), write
\(p^j:=\projC(\lambda^j+\ell(x^j))\) and \(e^j:=\lambda^j-p^j\).
Continuity of projection gives
\(p^j\to\widehat\lambda\), and \(e^j\to0\).
We argue by induction over the reduction stages. At a fixed stage,
\(q^j\) denotes the current projected point in the \(j\)th call.
Suppose \(q^j\to\widehat\lambda\) and the
shorter step satisfies \(\min\{\alpha_+^j,\alpha_-^j\}\ge\epsilon>0\)
along a subsequence. The unit directions admit a further subsequence
\(d^j\to d\), giving \(\norm d=1\) and
\(\widehat\lambda\pm\epsilon d\in C\).
Also, \(\norm{\nabla\ell(x^j)d^j}\le
\bar\kappa\norm{\ResidualC(z^j)}\to0\), so
\(\nabla\ell(x^*)d=0\).
Since \(\widehat\lambda\) is the midpoint of the limiting segment,
both endpoints belong to \(\mathcal F_{\min}(\widehat\lambda)\).
Thus \(d\in\parsp\mathcal F_{\min}(\widehat\lambda)\), contradicting
injectivity. Each reduction step therefore tends to zero.
If a call stops early, keep its returned point fixed for the remaining stages.
Starting from \(p^j\), induction over at most \(\dim C\) stages
gives \(\bar q^j\to\widehat\lambda\), hence \(\bar z^j\to\widehat z\).
\qedhere
\end{proof}

\endgroup

\section{Proximal Fallback Details}
\label{app:ppa-details}
\begingroup

To prove Proposition~\ref{prop:ppa-fallback-finite-exit}, we show that each
proximal subproblem can be solved in finitely many iterations and that the
resulting steps eventually meet the residual test. We first establish maximal
monotonicity, which allows us to use the proximal-point convergence theorem.

\begin{proposition}
\label{prop:general-maximal-monotonicity}
Under Assumption~\ref{ass:baseline}, \(\operatorC\) is maximal monotone with
\(\operatorC^{-1}(0)=\ZC\).
\end{proposition}
\begin{proof}
Under Assumption~\ref{ass:baseline}, the mapping \((x,\lambda)\mapsto(\nabla g(x)+\nabla\ell(x)\lambda,-\ell(x))\) is continuous on \(\Omega_C\).
It is also monotone there: expanding the inner product in the definition of monotonicity gives nonnegative terms from the convexity of \(g\) and each \(\ell_i\), with the latter weighted by the nonnegative dual components.
Since \(\Omega_C\) is nonempty, closed, and convex, \citet[Example~12.48]{rockafellarwets1998} give maximal monotonicity of \(\operatorC\).
Finally, \(\operatorC^{-1}(0)=\ZC\) follows from Proposition~\ref{prop:general-residual-kkt}.
\qedhere
\end{proof}

Fix a feasible center \(y^t=(x^t,\lambda^t)\) and parameters satisfying
\eqref{eq:ppa-parameter-policy}. The exact proximal step solves
\(0\in\operatorC(y)+\tau^t(y-y^t)\). Define
\[
 \begin{aligned}
 \lambda_t(x)&=\projC(\lambda^t+(\tau^t)^{-1}\ell(x)),\\
 \Psi_t(x)&=g(x)+\frac{\tau^t}{2}\norm{x-x^t}^2+
 \max_{\lambda\in C}\left\{\lambda^\top\ell(x)
                 -\frac{\tau^t}{2}\norm{\lambda-\lambda^t}^2\right\}.
 \end{aligned}
\]
The maximizer in \(\Psi_t(x)\) is unique and equals \(\lambda_t(x)\), so
\begin{equation}\label{eq:ppa-reduced-gradient}
 \nabla\Psi_t(x)=\tau^t(x-x^t)+\nabla g(x)+\nabla\ell(x)\lambda_t(x).
\end{equation}
Thus the proximal inclusion is equivalent to
\(\lambda=\lambda_t(x)\) and \(\nabla\Psi_t(x)=0\).
The function \(\Psi_t\) is \(\tau^t\)-strongly convex, so its unique
minimizer gives the exact step.

To meet \eqref{eq:ppa-subproblem-accuracy}, it suffices to find
\(x^{t+1}\) with \(\norm{\nabla\Psi_t(x^{t+1})}\le\eta^t\) and set
\(y^{t+1}=(x^{t+1},\lambda_t(x^{t+1}))\).
Indeed, projection optimality and \eqref{eq:ppa-reduced-gradient} give
\begin{equation}\label{eq:ppa-inclusion-certificate}
 \binom{\nabla\Psi_t(x^{t+1})}{0}
 \in\operatorC(y^{t+1})+\tau^t(y^{t+1}-y^t).
\end{equation}
Algorithm~\ref{alg:ppa-inner} reaches this gradient tolerance by Armijo
backtracking. Fix \(\alpha_{\rm A}>0\) and
\(\sigma_{\rm A},\beta_{\rm A}\in(0,1)\).

\begin{algorithm}[H]
\caption{Backtracking solve for one proximal subproblem}
\label{alg:ppa-inner}
\begingroup
\small
\algrenewcommand\algorithmicindent{1.05em}
\algtext*{EndIf}
\algtext*{EndFor}
\begin{algorithmic}[1]
\setlength{\itemsep}{0pt}
\setlength{\parsep}{0pt}
\Require feasible center \(y^t\), \(\tau^t>0\), tolerance \(\eta^t>0\), and
\(x^{(0)}\).
\For{\(h=0,1,\ldots\)}
 \State \(g_h\gets\nabla\Psi_t(x^{(h)})\).
 \If{\(\norm{g_h}\le\eta^t\)}
  \State \(\lambda^+\gets\lambda_t(x^{(h)})\); \textbf{return}
  \(y^+=(x^{(h)},\lambda^+)\).
 \EndIf
 \State Choose the smallest integer \(\nu_h\ge0\) for which, with
 \(\alpha_h=\alpha_{\rm A}\beta_{\rm A}^{\nu_h}\),
 \[
  \Psi_t(x^{(h)}-\alpha_hg_h)
  \le\Psi_t(x^{(h)})
       -\sigma_{\rm A}\alpha_h\norm{g_h}^2.
 \]
 \State \(x^{(h+1)}\gets x^{(h)}-\alpha_hg_h\).
\EndFor
\end{algorithmic}
\endgroup
\end{algorithm}

\begin{lemma}\label{prop:ppa-inner-finite}
Under Assumption~\ref{ass:baseline}, Algorithm~\ref{alg:ppa-inner} terminates
after finitely many iterations for every feasible center \(y^t\),
\(\tau^t>0\), \(\eta^t>0\), and starting point. If its output is \(y^+=(x^+,\lambda^+)\), then
\(\norm{\nabla\Psi_t(x^+)}\le\eta^t\) and \(\lambda^+=\lambda_t(x^+)\).
\end{lemma}
\begin{proof}
Strong convexity makes the initial sublevel set of \(\Psi_t\) compact,
and every accepted iterate remains in it. The gradient is bounded on this
set, and trial step lengths are at most \(\alpha_{\rm A}\), so all trial
segments lie in a fixed compact convex set.
Assumption~\ref{ass:baseline} and nonexpansiveness of \(\projC\) make
\(\nabla\Psi_t\) Lipschitz on this set.
The descent lemma therefore gives the Armijo inequality for all sufficiently
small trial steps, uniformly over the iterates. Backtracking therefore
terminates, with accepted step lengths uniformly bounded away from zero. If the gradient norm stayed above \(\eta^t\), the objective
would decrease by a fixed positive amount at every iteration, contradicting
its lower boundedness. The stopping rule gives the stated output bounds.
\qedhere
\end{proof}

\begin{proof}[Proof of Proposition~\ref{prop:ppa-fallback-finite-exit}]
By Proposition~\ref{prop:general-maximal-monotonicity}, \(\operatorC\) is
maximal monotone with zero set \(\ZC\). Let \(\widehat y^{t+1}\) be the
exact proximal point with center \(y^t\) and parameter \(\tau^t\).
Monotonicity, together with \eqref{eq:ppa-subproblem-accuracy}, gives
\citep[Proposition~3, p.~882]{Rockafellar1976PPA}
\[
 \norm{y^{t+1}-\widehat y^{t+1}}
 \le\frac{1}{\tau^t}\operatorname{dist}\!\left(
 0,\operatorC(y^{t+1})+\tau^t(y^{t+1}-y^t)\right)
 \le\frac{\eta^t}{\tau^t}\le\varepsilon^t.
\]
Thus \eqref{eq:ppa-parameter-policy} supplies summable proximal errors and
parameters \((\tau^t)^{-1}\ge\tau_{\max}^{-1}>0\).
If the fallback did not terminate, the inexact PPA theorem
\citep[Theorem~1, p.~883]{Rockafellar1976PPA}, in finite dimensions, would
give \(y^t\to y^\infty\in\ZC\).
Continuity of \(\ResidualC\) then gives \(r(y^t)\to0\), so the positive
threshold \(\rho_{\rm P}r(y^0)\) is reached after finitely many substeps.
Lemma~\ref{prop:ppa-inner-finite} makes each inner solve finite.
\qedhere
\end{proof}
\endgroup

\Needspace{10\baselineskip}
\section{Spectral Geometry Details}
\label{app:spectral-details}

We first prove the projector formula in Proposition~\ref{prop:spectral-canonical-selector}.
We then prove the blockwise description and membership test in Proposition~\ref{prop:spectral-blockwise-boundary}.

\subsection{Minimal-face projector}

We use the following orthonormal basis for the space in Proposition~\ref{prop:spectral-canonical-selector}.
For a block \(\mathcal I=\{s+1,\ldots,s+t\}\), \(t\ge2\), let \(e_i\) denote the
\(i\)th standard coordinate vector, and define
\begin{equation}\label{eq:spectral-helmert-block-basis}
 h_{\mathcal I,\ell}:=
 \frac{1}{\sqrt{\ell(\ell+1)}}
 \left(\sum_{r=1}^{\ell}e_{s+r}-\ell e_{s+\ell+1}\right),
 \qquad \ell=1,\ldots,t-1,
\end{equation}
and set
\(V_{\mathcal I}:=[h_{\mathcal I,1}\ \cdots\
h_{\mathcal I,t-1}]\). For a singleton block,
\(V_{\mathcal I}\) has no columns. Thus one deterministic choice in the
sorted coordinates is \(\widetilde V(\widetilde q):=
[V_{\mathcal I_1}\ \cdots\ V_{\mathcal I_{b+1}}]\).

\begin{proof}[Proof of Proposition~\ref{prop:spectral-canonical-selector}]
Work in the sorted coordinates induced by \(Q\). Every active prefix constraint is an active subset constraint.
Conversely, suppose the constraint indexed by \(\varnothing\ne S\subsetneq[n]\) is active, and let \(k=|S|\).
Since \(\widetilde q\) is nonincreasing,
\(\mathbf1_S^\top\widetilde q\le\sum_{i=1}^k\widetilde q_i\le\Sigma_k\).
Equality holds throughout, so \(S\) selects \(k\) largest components and the \(k\)th prefix constraint is active.
If \(S=\{1,\ldots,k\}\), its row is already an active prefix row.
Otherwise, \(S\) differs from this prefix only by exchanging equal components across position \(k\), so \(\widetilde q_k=\widetilde q_{k+1}\).

Define the prefix slacks by \(\delta_0:=0\) and \(\delta_j:=\Sigma_j-\sum_{i=1}^j\widetilde q_i\), \(j=1,\ldots,n\).
On the run of equal components containing positions \(k\) and \(k+1\), the increments \(\delta_j-\delta_{j-1}=\sigma_j-\widetilde q_j\) are nonincreasing.
Since \(\delta_k=0\) and all slacks are nonnegative, the increment into \(k\) is nonpositive and the increment out of \(k\) is nonnegative. Their ordering forces both to be zero.
Repeating this argument in both directions shows that every prefix ending in this run, and the prefix immediately before it, has zero slack.
Exchanging equal components changes a subset row by a linear combination of differences of these prefix rows.
Starting from the active \(k\)th prefix row, these exchanges produce the row indexed by \(S\), which therefore lies in the same span.
Thus the active subset rows together with the total-mass row have the same span as the active prefix rows together with the total-mass row.

Consecutive differences of the active prefix rows, with the zero row first and the total-mass row last, give the block rows \(\mathbf1_{\mathcal I_j}^\top\).
Their common null space is
\[
 \left\{d:\mathbf1_{\mathcal I_j}^\top d=0,
 \quad j=1,\ldots,b+1\right\}
 =\parsp\mathcal F_{\min}(\widetilde q).
\]
The columns in \eqref{eq:spectral-helmert-block-basis} are orthonormal and span this space, so their orthogonal projector subtracts the mean on each block.
Permuting back proves \eqref{eq:spectral-canonical-selector}. Its membership in the Han--Sun family follows from Lemma~\ref{lem:rrc-all-active-hs}.
\qedhere
\end{proof}

\Needspace{6\baselineskip}
\subsection{Face membership}

\begin{proof}[Proof of Proposition~\ref{prop:spectral-blockwise-boundary}]
First, the face has the following description in the sorted coordinates:
\[
 \widetilde{\mathcal F}=
 \left\{v\in\R^n:
 \begin{array}{ll}
 \mathbf1_{\mathcal I_j}^\top v
 =\Sigma_{i_j}-\Sigma_{i_{j-1}}
 & (j=1,\ldots,b+1),\\
 \mathbf1_T^\top v
 \le\Sigma_{i_{j-1}+|T|}-\Sigma_{i_{j-1}}
 & (\varnothing\ne T\subsetneq\mathcal I_j)
 \end{array}\right\}.
\]
The block-mass equalities are differences of consecutive active prefix equalities, with the total-mass equality included as the final prefix.
For a nonempty proper subset
\(T\subsetneq\mathcal I_j\), combine \(T\) with the complete preceding
blocks. The corresponding global subset inequality in
\eqref{eq:spectral-permutahedron}, after subtracting the preceding block
masses, gives the displayed local inequality.

Conversely, let \(S\subsetneq[n]\) and write
\(T_j:=S\cap\mathcal I_j\). An empty \(T_j\) contributes zero, a full
\(T_j=\mathcal I_j\) is handled by the block-mass equality, and every other
\(T_j\) is handled by its local inequality. Summing these bounds selects
\(|T_j|\) entries of \(\bsig\) from each block. Their total is no larger
than the sum of the \(|S|\) largest entries of \(\bsig\), namely
\(\Sigma_{|S|}\).
Hence every global subset inequality holds, and summing the block masses recovers all active prefix equalities, including total mass.
The proof of Proposition~\ref{prop:spectral-canonical-selector}
shows that, within \(\permsig\), these active prefix equalities describe the minimal face.
Hence the point belongs to \(\widetilde{\mathcal F}\), proving the block representation.

For a fixed cardinality \(k\), the largest subset sum in a block is the sum of
its \(k\) largest components. Moreover,
\(\mathbf1_{\mathcal I_j}^{\top}\widetilde d=0\) because
\(\widetilde d\in\parsp\widetilde{\mathcal F}\), so every trial point preserves
the block masses. Sorting and checking the proper prefix sums therefore gives
the stated equivalence and cost.
\qedhere
\end{proof}

\end{appendices}
\clearpage
\bibliographystyle{abbrvnat}
\bibliography{ref}
\end{document}